\documentclass{article}
\usepackage{amsmath,amsfonts}
\usepackage{amsthm}
\usepackage[numbers]{natbib}
\usepackage[colorlinks=true,             linkcolor=red, citecolor=red]{hyperref}
\usepackage{amsmath}
\usepackage{amsfonts}
\usepackage{amssymb}
\usepackage{graphicx}

\newtheoremstyle{mystyle}
  {3pt}{3pt}
  {\itshape}
  {}
  {\bfseries}
  {.}
  {.5em}
  {\thmname{#1}\thmnumber{ #2}\thmnote{ [#3]}}
\theoremstyle{mystyle}
\newtheorem{theorem}{Theorem}
\newtheorem{lemma}[theorem]{Lemma}

\newtheorem{definition}[theorem]{Definition}

\newtheorem{remark}[theorem]{Remark}

\newtheorem{condicionCaux}{Condition}

\renewenvironment{proof}[1][Proof]{\noindent\textbf{#1.} }{\ \rule{0.5em}{0.5em}}

\begin{document}

\title{Weak exponential attractors for non-strict multivalued semiflows with
application to reaction-diffusion equations}
\author{Jimmy Lloreda$^{1,2}$, Jos\'{e}\ Valero$^{1}$ \\
$^{1}${\small Instituto Universitario de Investigaci\'{o}n en Matem\'{a}%
ticas, Ciencia de Datos e Inteligencia Artificial}\\
{\small Universidad Miguel Hern\'{a}ndez de Elche}\\
{\small 03202 Elche, Spain}\\
{\small jimmy.lloreda@goumh.umh.es; jvalero@umh.es}\\
$^{2}${\small Departamento de Matem\'{a}ticas y Estad\'{\i}stica}\\
{\small Universidad de C\'{o}rdoba}\\
{\small Monter\'{\i}a, Colombia}\\
{\small jhlloreda@correo.unicordoba.edu.co }}
\date{}
\maketitle

\begin{abstract}
In this paper, we study the existence of weak exponential attractors for
non-strict multivalued semiflows, extending previous work in which the
existence of exponential attractors for strict semiflows was established.
The concept of an exponential attractor is weakened with respect to the
single-valued case as no estimates of the Hausdorff or fractal dimensions
are required.

As an application, we consider a reaction-diffusion equation lacking
uniqueness of solutions and prove the existence of exponential attractors
for the multivalued semiflows generated by its weak, regular and strong
solutions. The results are obtained without assuming Lipschitz conditions on
the nonlinearity or boundedness of its derivative, thus extending previous
results to a broader class of nonlinearities. The price for this greater
generality is that no estimates for the fractal dimension of the resulting
attractors are obtained.
\end{abstract}

\bigskip



\bigskip 

\section{Introduction}

The theory of exponential attractors constitutes one of the most important
tools for studying the long-term asymptotic behavior of infinite-dimensional
dissipative dynamical systems. Exponential attractors have finite fractal
dimension and attract bounded subsets of the phase space exponentially fast,
providing a more precise description of the limiting dynamics and an
effective tool for the qualitative analysis and numerical approximation of
evolution equations.

Over the last decades, the theory of exponential attractors has undergone
significant development, both in its abstract foundations and in its
applications to partial differential equations. Initially, general methods
were developed for their construction in autonomous dissipative dynamical
systems. In \cite{BabNic1995, EFNT1994}, a general result on existence of
exponential attractors in Hilbert spaces using the so-called squeezing
property was proved. An alternative method to construct exponential
attractors was developed in \cite{EfendMiranvilleZelik2000,DN2001}, which is
more easily applicable. In this context, a crucial advance was the extension
of the theory from Hilbert spaces to general Banach spaces by decomposing
the semigroup into a contraction and a compact operator, without requiring
strict squeezing conditions. These results were generalized later on in \cite%
{Prazak,ZhongZhong12}.

In parallel, the theory was extended to the study of nonautonomous dynamical
systems. Along these lines, the first algorithm for constructing uniform
exponential attractors for nonautonomous first-order evolution equations
were developed in \cite{Fabrie1998, Miranville98}. If we consider pullback
attraction, then the explicit time dependence requires the asymptotic
dynamics to be described by families of compact sets depending on time. In
this regard, many authors worked on the development of the theory of
pullback exponential attractors, establishing construction methods, abstract
existence criteria, explicit estimates of the fractal dimension, and general
results for nonautonomous evolution processes, including formulations in
Banach spaces and systems with admissible exponential growth in the past 
\cite%
{CarvalhoSonner2013,Czaja2014,CzajaEfendiev2011I,EfendMiraZel2005,EfendievYamamotoYagi2011,HuCaraballo2024B,LangaMiranvilleReal2010,YangLi2018,ZhongZhong12}%
.

This theoretical framework has also been applied to a wide variety of
evolution equations, including Navier-Stokes equations \cite%
{DN2001,Fabrie1998,GalusiHnidMiranville}, reaction--diffusion systems on
bounded or unbounded domains \cite%
{BabNic1995,EfendMiran1999,EfendMiranvilleZelik2000,EfendMiraZel2003,EMZ04,EfendMiraZel2005,FabGalusi1996,LiWangZhao2015,LiZhangWei2015}%
, semilinear parabolic problems \cite{CzajaEfendiev2011I,CzajaEfendiev2011II}%
, nonlocal reaction-diffusion equations \cite{Aguilar, AguilarMarin26,
AguilarMarin27}, non-classical diffusion equations \cite{LiuMa09}, the
chemotaxis system \cite{EfendievYamamotoYagi2011}, the damped wave equation 
\cite{Azevedo2023,EMN1992,FGMZ04,Prazak}, Kirchhoff-type wave equations with
supercritical nonlinearities \cite{YangLi2018} or plate equations \cite%
{Aouadi2024}, among many others.

Despite significant advances achieved in the theory of exponential
attractors for single-valued dynamical systems, its extension to multivalued
semiflows remains limited because estimating the Hausdorff and fractal
dimensions of attractors of multivalued semiflows is still an open problem.
This is because known results for semigroups in this direction rely on
Lipschitz and contracting properties that are not satisfied by multivalued
semiflows.

A significant extension of the classical autonomous framework was the
introduction of globally exponentially $\kappa$-dissipative semigroups,
based on the Kuratowski measure of noncompactness \cite{ZKYZ2017}. This
framework provides a general criterion for the existence of a positively
invariant set that exponentially attracts any bounded set. Thus, this result
significantly improves the rate of attraction with respect to the global
attractor, for which convergence can be very slow. The downside is that
minimality is lost. In addition, exponential $\kappa$-dissipativity alone
does not guarantee that such a set has finite fractal dimension; additional
regularity assumptions on the semigroup and the assumption that the global
attractor possesses finite Hausdorff dimension are required to establish
this property \cite[Theorem 4.3]{ZKYZ2017}.

Subsequently, this approach was used to study the existence of exponential
attractors for multivalued dynamical systems in \cite{WangYang2019},
demostrating for strict multivalued semiflows that exponential $\kappa $%
-dissipativity implies the existence of a compact set which is positively
invariant and attracts any bounded set at an exponential rate. However, the
absence of Lipschitz-type regularity assumptions has a natural consequence:
the framework developed here aims to establish the existence and exponential
attraction of the resulting sets, but does not, in general, provide explicit
bounds for their fractal dimension. Consequently, the exponential attractor
could, in general, have finite or infinite fractal dimension. The abstract
results are applied to delay differential equations of several types under
rather general assumptions. In particular, this work does not require a
Lipschitz condition on the nonlinearity, but only continuity, growth, and
dissipativity conditions. Thus, a trade-off is established between the
generality of the assumptions imposed on the nonlinearity and the
dimensional information that can be obtained for the attractors.

It is worth pointing out that positive invariance relies on the assumption
of strictness for the multivalued semiflow. Hence, it is natural to ask what
happens when the semiflow is not strict. For this aim, we consider a weaker
invariance property. Namely, we define a weak exponential attractor as a
compact set which is weakly positively invariant and attracts any bounded
set at an exponential rate. Weak positively invariance means that for any
initial condition in a set, there exists at least a trajectory lying within
this set forward in time.

The main objective of this work is to develop an abstract framework for the
existence of weak exponential attractors for non-strict multivalued
semiflows and to apply it to reaction-diffusion equations lacking uniqueness
of solutions.

First, in Section 3, sufficient conditions are established for the existence
of weak exponential attractors for globally exponentially $\kappa$%
-dissipative non-strict multivalued semiflows.

Second, in Section 4, the abstract framework is applied to a multivalued
semiflow associated with a reaction--diffusion equation, yielding existence
results for exponential attractors for the semiflows generated by weak,
regular and strong solutions. In the case of weak and strong \ solutions,
the semiflow is strict, whereas for regular solutions, it can be non-strict.
The results show that the existence of the exponential attractor can be
established without imposing Lipschitz conditions or bounds on the
derivatives of the nonlinearity. Thus, it is obtained under much weaker
conditions than in previous literature on reaction-diffusion equations
concerning exponential attractors, although, as a trade-off, no explicit
estimates of their fractal dimension are obtained.


\section{The Kuratowski measure of noncompactness and some preliminary
results}

This section introduces the basic concepts related to the Kuratowski measure
of noncompactness and states some of its most relevant properties, which
will be used in the development of the subsequent results. We also recall
the definitions and some fundamental results from the theory of multivalued
dynamical systems that will be used throughout this work. For a more
detailed treatment of these topics, we refer to \cite{KDeimling,SY2002}.

The Kuratowski measure of noncompactness plays a fundamental role in the
study of the asymptotic behavior of infinite-dimensional dynamical systems.
In particular, it has been used to characterize the asymptotic compactness
of semigroups, for instance through the $\omega$-compactness property, as
well as to establish the existence of global attractors; see, for example, 
\cite{SunYangZhong2006,ZhongSunNiu2005}. Subsequently, it was observed that
the rate of decay of this measure also provides information about the rate
at which trajectories converge toward compact invariant sets. This led to
the introduction of the concept of exponential $\kappa$-dissipativity, which
provides a criterion ensuring the existence of positively invariant compact
sets with exponential attraction properties; see \cite{ZKYZ2017}. The
results presented in this section will serve as a foundation for the
development of the theory presented in this work.

Throughout this paper, $(X,\rho)$ is a metric space, $\mathbb{R}%
^{+}=[0,\infty)$, $P(X)$ denotes the family of all nonempty subsets of $X$, $%
\mathcal{C}(X)$ denotes the family of all nonempty closed subsets of $X$,
and $\mathcal{K}(X)$ denotes the family of all nonempty compact subsets of $X
$.

\begin{definition}
Let $A$ be a bounded subset of $X$. The measure of noncompactness $\kappa(A)$
is defined by 
\begin{equation*}
\kappa(A)=\inf\{\delta>0\mid A\text{ admits a finite covering by sets of
diameter }\leq\delta\}. 
\end{equation*}
\end{definition}

\begin{definition}
Let $A,B\subset X$ be two nonempty subsets. The \textit{directed Hausdorff
semidistance} from $B$ to $A$ is defined by 
\begin{equation*}
d(B,A)=\sup_{x\in B}\inf_{y\in A}\rho(x,y). 
\end{equation*}
The \textit{Hausdorff distance} between $A$ and $B$ is defined as 
\begin{equation*}
d_{H}(A,B)=\max\{\,d(A,B),\,d(B,A)\,\}. 
\end{equation*}
\end{definition}

\begin{definition}
Let $y_{0}\in X$, $A\subset X$, and $\delta>0$. The closed ball centered at $%
y_{0}$ with radius $\delta$ is defined by 
\begin{equation*}
\mathcal{O}(y_{0},\delta)=\{\,y\in X:\rho(y,y_{0})\leq\delta\,\}. 
\end{equation*}

The closed $\delta$-neighborhood of the set $A$ is defined by 
\begin{equation*}
\mathcal{O}(A,\delta)=\{\,y\in X:d(y,A)\leq\delta\,\}. 
\end{equation*}

\begin{lemma}
\label{propiedadesprincmedidanocompa}\cite[Proposition 7.2]{KDeimling} Let $%
(X,\rho)$ be a complete metric space. Then:

\begin{enumerate}
\item $\kappa(B)=0$ if and only if $\overline{B}$ is compact;

\item if $M$ is a Banach space, then $\kappa(B_{1}+B_{2})\leq\kappa
(B_{1})+\kappa(B_{2})$;

\item $\kappa(B_{1})\leq\kappa(B_{2})$ whenever $B_{1}\subset B_{2}$;

\item $\kappa(B_{1}\cup B_{2})\leq\max\{{\kappa(B_{1}),\kappa(B_{2})\}}$;

\item $\kappa(B)=\kappa(\overline{B})$.
\end{enumerate}
\end{lemma}
\end{definition}

\begin{lemma}
\label{medidacompacidadyespaciobanac}\cite[Lemma 2.3]{MWZ} Let $X$ be an
infinite-dimensional Banach space and let $B(\varepsilon)$ be a ball of
radius $\varepsilon$. Then $\kappa(B(\varepsilon))=2\varepsilon.$
\end{lemma}

\begin{lemma}
\label{medidacompacidadyproyeccion}\cite[Lemma 2.4]{MWZ} Let $X$ be an
infinite-dimensional Banach space with the decomposition 
\begin{equation*}
X=X_{1}\oplus X_{2},\qquad\dim X_{1}<\infty. 
\end{equation*}
Let $P:X\rightarrow X_{1}$ and $Q:X\rightarrow X_{2}$ be the canonical
projections, and let $A$ be a bounded subset of $X$. If the diameter of $QA$
is less than $\varepsilon$, then $\kappa(A)<\varepsilon$.
\end{lemma}

From now on, we consider $X$ to be a complete metric space.

\begin{definition}
A mapping $G:\mathbb{R}^{+}\times X \rightarrow P(X)$ is called a
multivalued semiflow (m-semiflow) on $X$ if:

\begin{enumerate}
\item $G(0,x)={x}$, $\forall,x\in X$,

\item $G(t+s,x)\subset G(t,G(s,x))$, $\forall,t,s\in\mathbb{R}^{+}$, $%
\forall,x\in X$,
\end{enumerate}

where 
\begin{equation*}
G(t,B)=\underset{x\in B}{\bigcup}G(t,x), \qquad B\subset X. 
\end{equation*}

The multivalued semiflow $G$ is called strict if 
\begin{equation*}
G(t+s,x)=G(t,G(s,x)),\qquad\forall,t,s\in\mathbb{R}^{+},\quad\forall,x\in X. 
\end{equation*}

We also say that the mapping $G$ generates (or simply is) a multivalued
dynamical system. Its asymptotic behavior is typically characterized by a
global attractor.
\end{definition}


\begin{definition}
Let $G$ be a multivalued semiflow on $X$.

\begin{enumerate}
\item A bounded set $\mathcal{U} \subset X$ is called an absorbing set for $G
$ if, for every bounded set $B \subset X$, there exists $T_{0} = T_{0}(B) \in%
\mathbb{R}^{+}$ such that 
\begin{equation*}
G(t,B) \subset\mathcal{U}, \quad\forall\, t \geq T_{0}. 
\end{equation*}

\item $G$ is said to be $\omega$-compact if, for any bounded subset $B$ of $X
$ and every $\varepsilon> 0$, there exists $T_{1} = T_{1}(B,\varepsilon) \in%
\mathbb{R}^{+}$ such that 
\begin{equation*}
\kappa\left( \bigcup_{t \geq T_{1}} G(t,B)\right) \leq\varepsilon, 
\end{equation*}
where $\kappa$ is the measure of noncompactness.
\end{enumerate}
\end{definition}


\begin{definition}
A set $\mathcal{A}\subset X$ is called a global attractor for the
multivalued semiflow $G$ if:

\begin{enumerate}
\item $\mathcal{A}$ is negatively invariant, that is, 
\begin{equation}
\mathcal{A}\subset G(t,\mathcal{A}),\ \ \forall,t\in\mathbb{R}^{+};
\end{equation}

\item $\mathcal{A}$ is attracting, that is, for every bounded set $B\subset X
$, 
\begin{equation}  \label{eq:atractor-atrayente}
d(G(t,B),\mathcal{A}) \rightarrow0, \text{ as } t\rightarrow+\infty,
\end{equation}
for every bounded set $B$ of $X$.
\end{enumerate}
\end{definition}

We observe that, if the global attractor is bounded, then the global
attractor $\mathcal{A}$ is minimal, that is, for any set $Y$ satisfying %
\eqref{eq:atractor-atrayente}, we have $\mathcal{A} \subset\overline{Y}$. In
many applications, the global attractor often has additional properties,
such as compactness or strict invariance. In particular, we say that $%
\mathcal{A}$ is invariant if $\mathcal{A}=G(t,\mathcal{A})$ for every $t\geq0
$.


\begin{definition}
The multivalued mapping $x\rightarrow G(t,x)$ is said to be upper
semicontinuous if, for any neighborhood $\mathcal{N}$ of $G(t,x)$, there
exists $\delta>0$ such that $G(t,y)\subset\mathcal{N}$ whenever $\rho
(y,x)<\delta$.

If $G$ is upper semicontinuous, then, for every $\varepsilon>0$, there
exists $\delta>0$ such that 
\begin{equation*}
d(G(t,x),G(t,y))<\varepsilon\quad\text{if}\quad\rho(x,y)<\delta. 
\end{equation*}

The converse is true if $G$ takes compact values.
\end{definition}


\begin{definition}
A multivalued semiflow $G$ on $X$ is said to be globally exponentially $%
\kappa$-dissipative if, for every bounded set $B\subset X$, there exist
positive constants $C_{0}$ and $\alpha_{0}$ such that 
\begin{equation}
\kappa\left( \overline{\underset{t\geq s}{\bigcup}G(t,B)}\right) \leq
C_{0}e^{-\alpha_{0}s},\qquad\forall s\geq0,   \label{kDiss}
\end{equation}
where $\kappa$ is the Kuratowski measure of noncompactness.
\end{definition}



\begin{definition}
Let $G$ be a multivalued semiflow on $X$. A compact set $\mathcal{A}^{\ast}$
is called an exponential attractor for $G$ if:

\begin{enumerate}
\item $\mathcal{A}^{\ast}$ is positively invariant, that is, 
\begin{equation*}
G(t,\mathcal{A}^{\ast})\subset\mathcal{A}^{\ast},\quad\forall,t\geq0, 
\end{equation*}

\item $\mathcal{A}^{\ast}$ attracts every bounded set of $X$ exponentially,
that is, there exist $T\geq0$ and $\alpha,C>0$ such that 
\begin{equation*}
d(G(t,B),\mathcal{A}^{\ast})\leq C,e^{-\alpha t}, \quad\forall,t\geq T,\
\forall,B\text{ bounded}. 
\end{equation*}
\end{enumerate}
\end{definition}

\begin{remark}
The above definition differs from the classical notion of an exponential
attractor in that it does not require the attractor set to have finite
fractal dimension. This choice is appropriate for the setting of multivalued
semiflows considered in this work and is consistent with the objectives of
the theory developed herein.
\end{remark}



\begin{theorem}
\label{existenciaatractorexponencial}\cite[Theorem 8]{WangYang2019} Let $G$
be a multivalued dynamical system on $X$, and suppose that $G(t,\cdot
):X\rightarrow K(X)$ is upper semicontinuous for every $t\in\mathbb{R}^{+}$.
Assume that $G$ is a strict semiflow, has a bounded absorbing set $%
B_{0}\subset X$, and is exponentially $\kappa$-dissipative. Then $G$ has an
exponential attractor.
\end{theorem}


Consider the space $W^{+}=C(\mathbb{R}^{+};X)$ and let $\mathcal{R}\subset
W^{+}$ be a set of functions. Consider the following properties:

\begin{enumerate}
\item[(H1)] For every $x\in X$, there exists $\varphi\in\mathcal{R}$ such
that $\varphi(0)=x; $

\item[(H2)] $\varphi^{\tau}(\cdot)=\varphi(\cdot+\tau)\in\mathcal{R}$, if $%
\varphi\in\mathcal{R}$, for every $\tau\geq0$;

\item[(H3)] If $\varphi_{1},\varphi_{2}\in\mathcal{R}$ are such that $%
\varphi_{2}(0)=\varphi_{1}(s),\ s>0,$ then the function $\varphi$ defined by 
\begin{equation*}
\varphi(t)=\left\{ 
\begin{array}{ll}
\varphi_{1}(t), & \mbox{if }t\leq s, \\ 
\varphi_{2}(t-s), & \mbox{if }t>s,%
\end{array}
\right. 
\end{equation*}
belongs to $\mathcal{R}$;

\item[(H4)] If $\varphi_{n}\in\mathcal{R}$ is a sequence such that $%
\varphi_{n}(0)\rightarrow x_{0}$ for some $x_{0}\in X$, then there exist a
subsequence ${\varphi_{n_{k}}}$ and a function $\varphi_{0}\in\mathcal{R}$
such that 
\begin{equation*}
\varphi_{n_{k}}(t)\rightarrow\varphi_{0}(t) 
\end{equation*}
uniformly on compact subsets of $[0,\infty)$.
\end{enumerate}

Define the mapping $G:\mathbb{R}^{+}\times X\rightarrow P(X)$ associated
with the family $\mathcal{R}$ by 
\begin{equation}
y\in G(t,x)\ \text{if and only if there is }\varphi\in\mathcal{R}\ \text{%
such that }y=\varphi(t),\ \varphi(0)=x. 
\label{semiflujoasociadoaconjuntodefunciones}
\end{equation}


\begin{definition}
A point $z\in X$ is called a fixed point of $\mathcal{R}$ if $%
\varphi(t)\equiv z\in\mathcal{R}$. The set of all fixed points will be
denoted by $\mathfrak{R}_{\mathcal{R}}$. A point $z\in X$ is called a fixed
point of $G$ if $z\in G(t,z)$ for all $t\geq0$. A function $\gamma:\mathbb{R}%
\rightarrow X$ is called a complete trajectory of $\mathcal{R}$ if 
\begin{equation*}
\gamma(\cdot+h)|_{[0,+\infty)}\in\mathcal{R},\quad\forall h\in\mathbb{R}. 
\end{equation*}
\end{definition}

(H1) and (H2) imply that every fixed point of $\mathcal{R}$ is a fixed point
of $G$. If (H1)--(H4) hold, then the two concepts are equivalent \cite[Lemma
7]{KKV14}.


Let $\mathbb{K}$ denote the set of all bounded complete trajectories of $%
\mathcal{R}$. The following result shows that the global attractor of $G$ is
the union of all bounded complete trajectories.

\begin{theorem}
\label{relaciontrayectoriascompletas}\cite[Theorem 9]{KKV14} Suppose that $%
(H1)$--$(H2)$ and $(H4)$ hold and that $G$ possesses a compact global
attractor $\Theta$. Then 
\begin{equation*}
\Theta=\{\gamma(0):\gamma(\cdot)\in\mathbb{K}\}=\bigcup_{t\in\mathbb{R}%
}\{\gamma(t):\gamma(\cdot)\in\mathbb{K}\}. 
\end{equation*}
\end{theorem}


\begin{definition}
A set $A\subset X$ is called weakly positively invariant if, for every $x\in
A$, there exists a trajectory $\varphi\in\mathcal{R}$ through $x$ such that $%
\varphi([0,\infty))\subset A.$
\end{definition}

\begin{lemma}
\label{existenciadem-flujoestricto}\cite[Lemma 9]{KPV} Suppose that $(H1)$--$%
(H2)$ hold. Then $G$ is a multivalued semiflow. Moreover, if $(H3)$ also
holds, then $G$ is a strict m-semiflow.
\end{lemma}


\begin{definition}
A compact set $\mathcal{A}^{\ast}$ is called a weak exponential attractor
for $G$ if:

\begin{enumerate}
\item $\mathcal{A}^{\ast}$ is weakly positively invariant,

\item $\mathcal{A}^{\ast}$ attracts every bounded set of $X$ exponentially,
that is, there exist $T\geq0$ and $\alpha,C>0$ such that 
\begin{equation*}
d(G(t,B),\mathcal{A}^{\ast})\leq Ce^{-\alpha t},\quad\forall t\geq T,\
\forall B\text{ bounded.}
\end{equation*}
\end{enumerate}
\end{definition}



\begin{theorem}
\label{existenciadeatractor}\cite[Theorem 4 and Remarks 7 and 8]{MeVa98} Let 
$G$ be a multivalued semiflow such that $G(t,\cdot):X\rightarrow P(X)$ has a
closed graph. If there exists a compact subset $K$ of $X$ such that 
\begin{equation*}
d(G(t,B),K)\rightarrow0\quad\text{as}\quad t\rightarrow\infty, 
\end{equation*}
for any bounded subset $B\subset X$, then $G$ has a compact global attractor 
$\mathcal{A}$, which is the minimal closed set that attracts every bounded
subset $B\subset X$. Moreover, 
\begin{equation*}
\mathcal{A}=\omega(K)=\bigcap_{t\geq0}\overline{\bigcup_{\tau\geq t}\Phi
(\tau,K)}\subset K. 
\end{equation*}
If $G$ is strict, then $\mathcal{A}$ is invariant.
\end{theorem}



\begin{lemma}
\label{flujoINTERMEDIOestrictograficacerrada}\cite[Lemma 14]{KV13} Let $G$
be the semiflow associated with $\mathcal{R}$ defined in %
\eqref{semiflujoasociadoaconjuntodefunciones}. Assume that $(H1)$, $(H2)$,
and $(H4)$ hold. Then the mapping $(t,x)\rightarrow G(t,x)$ has a closed
graph and is upper semicontinuous.
\end{lemma}



\begin{theorem}
\label{existenciaatractorglobalw-limite}\cite[Theorem 5]{WangYang2019} Let $G
$ be a multivalued dynamical system on $X$. Suppose that $G(t,\cdot
):X\rightarrow C(X)$ is upper semicontinuous for every $t\in\mathbb{R}^{+}$.
Then $G$ has a unique global attractor $\mathcal{A}$ given by 
\begin{equation*}
\mathcal{A}=\omega(B_{0})=\bigcap_{s\geq0}\overline{\bigcup_{t\geq
s}G(t,B_{0})}
\end{equation*}
if and only if $G$ is $\omega$-limit compact and $G$ has a bounded absorbing
set $B_{0}\subset X$.
\end{theorem}


\section{Exponential attractors for non-strict multivalued semiflows}


In this section, we present the main result concerning the existence of weak
exponential attractors for non-strict multivalued semiflows. First, we study
the relationship between exponential attractors of strict and non-strict
semiflows and show how exponential $\kappa$-dissipativity can be transferred
between them. Second, using the Kuratowski measure of noncompactness and the
so-called Condition $(C^{\ast})$, we obtain the main existence result for a
weak exponential attractor.

\begin{lemma}
\label{flujoINTERMEDIOestrictocompacto} Let $\mathcal{R}\subset W^{+}$. If $G
$ is the semiflow associated with $\mathcal{R}$ defined in %
\eqref{semiflujoasociadoaconjuntodefunciones}, which satisfies (H1), (H2),
and (H4), then, for each $t\geq0$ and $x\in X$, $G(t,x)$ is compact.
\end{lemma}

\begin{proof}
Let $t\geq0$ and $x\in X$. Let $\{y_{n}\}\in G(t,x)$ be a sequence. Then, for
each $n\in\mathbb{N}$, there exists $\varphi_{n}\in\mathcal{R}$ such that
\[
y_{n}=\varphi_{n}(t),\quad\varphi_{n}(0)=x,
\]
hence $\varphi_{n}(0)=x\underset{n\rightarrow\infty}{\longrightarrow}x$. By
(H4), there exist $n_{k}\in\mathbb{N}$ and $\varphi_{0}\in\mathcal{R}$ such
that $\varphi_{n_{k}}(\tau)\rightarrow\varphi_{0}(\tau)$ for every $\tau\geq
0$. In particular, $\varphi_{n_{k}}(0)\rightarrow\varphi_{0}(0)$, hence
$\varphi_{0}(0)=x$ and $y_{n_{k}}=\varphi_{n_{k}}(t)\rightarrow\varphi
_{0}(t)\in G(t,x)$. Therefore, $G(t,x)$ is compact.
\end{proof}


\begin{lemma}
\label{A} If $G$ is a non-strict semiflow and $G \subset S$, where $S$ is a
strict semiflow that has an exponential attractor $\mathcal{A}^{\ast}$, then 
$\mathcal{A}^{\ast}$ is also an exponential attractor for $G$.
\end{lemma}

\begin{proof}
Let $\mathcal{A}^{\ast}$ be an exponential attractor for $S$. Then
$\mathcal{A}^{\ast}$ is positively invariant for $S$, that is,
$S(t,\mathcal{A}^{\ast})\subset\mathcal{A}^{\ast}$ for all $t\geq0$, and
$\mathcal{A}^{\ast}$ attracts exponentially every bounded set $B$ with respect
to $S$, that is, there exist positive constants $C$ and $\alpha$ such that
\begin{equation}
d(S(t,B),\mathcal{A}^{\ast})\leq Ce^{-\alpha t},\ \forall t\geq0.
\label{LemaAeq1}%
\end{equation}
Now, let $t\geq0$ and let $B\subset X$ be bounded. Since $G\subset S$, we have
$G(t,\mathcal{A}^{\ast})\subset S(t,\mathcal{A}^{\ast})$ and $G(t,B)\subset
S(t,B)$. Hence, $G(t,\mathcal{A}^{\ast})\subset\mathcal{A}^{\ast}$ and
$d(G(t,B),\mathcal{A}^{\ast})\leq d(S(t,B),\mathcal{A}^{\ast})$. Therefore, by
\eqref{LemaAeq1},
\begin{equation}
d(G(t,B),\mathcal{A}^{\ast})\leq Ce^{-\alpha t},\ \forall t\geq0.
\label{LemaAeq2}%
\end{equation}
Hence, $\mathcal{A}^{\ast}$ is an exponential attractor for $G$.
\end{proof}



\begin{lemma}
\label{LemaB} Let $\mathcal{R}\subset W^{+}$ be a set of functions
satisfying (H1)-(H2). Consider also another set of functions $\mathcal{K}%
\subset C(\mathbb{R}^{+};X)$ such that $\mathcal{R}\subset\mathcal{K}$ and
satisfying (H1)-(H4). Let $G$ be the non-strict semiflow associated with the
family $\mathcal{R}$ and $S$ be the strict semiflow associated with the
family $\mathcal{K}$. If $S$ has a bounded absorbing set $B$ and $S$ is
globally exponentially $\kappa$-dissipative, then $G$ possesses an
exponential attractor $\mathcal{A}^{\ast}$.
\end{lemma}

\begin{proof}
By (H1)-(H3) and Lemma \ref{existenciadem-flujoestricto}, $S$ is a strict
multivalued semiflow. Moreover, by (H4) and Lemmas
\ref{flujoINTERMEDIOestrictograficacerrada},
\ref{flujoINTERMEDIOestrictocompacto}, the mapping $(t,x)\rightarrow S(t,x)$
has a closed graph, is upper semicontinuous and has compact values. Now, since
$S$ has a bounded absorbing set and $S$ is globally exponentially $\kappa
$-dissipative, by Theorem \ref{existenciaatractorexponencial}, $S$ possesses
an exponential attractor, say $\mathcal{A}^{\ast}$. Given that $G\subset S$,
then by Lemma \ref{A}, $\mathcal{A}^{\ast}$ is an exponential attractor for
$G$.
\end{proof}




\begin{theorem}
\label{existenciaatractorexponencialdebil}Let $\mathcal{R}\subset W^{+}$ and
suppose that (H1), (H2), and (H4) are satisfied. Let $G$ be the semiflow
associated with the family $\mathcal{R}$, which possesses a bounded
absorbing set $B_{0}\subset X$. Suppose, in addition, that $%
\bigcup_{t\geq0}G(t,B)$ is bounded for every bounded set $B\subset X$, and
that $G$ is globally exponentially $\kappa$-dissipative. Then there exists a
weak exponential attractor for $G$.
\end{theorem}

\begin{proof}
By (H1), (H2), (H4), and Lemmas \ref{existenciadem-flujoestricto} and
\ref{flujoINTERMEDIOestrictocompacto}, $G:\mathbb{R}\times X\rightarrow K(X)$
is a multivalued semiflow. By Lemma
\ref{flujoINTERMEDIOestrictograficacerrada}, the mapping $(t,x)\longrightarrow
G(t,x)$ has a closed graph and is upper semicontinuous. Also, (\ref{kDiss})
implies that $G$ is $\omega$-limit compact. By Theorem
\ref{existenciaatractorglobalw-limite}, $G$ possesses a compact attractor
$\mathcal{A}$, which is given by
\[
\mathcal{A}=\omega(B_{0})=\underset{t\geq0}{\bigcap}\ \overline{\underset{\tau
\geq t}{\bigcup}\ G(\tau,B_{0})}\subset B_{0}.
\]
By Theorem \ref{relaciontrayectoriascompletas},
\[
\mathcal{A}=\{\gamma(0):\gamma(\cdot)\in\mathbb{K}\}=\bigcup_{t\in\mathbb{R}%
}\{\gamma(t):\gamma(\cdot)\in\mathbb{K}\},
\]
hence $\mathcal{A}$ is weakly positively invariant. Since $G$ is globally
exponentially $\kappa$-dissipative, there exist positive constants $C_{0}$ and
$\alpha_{0}$ such that
\begin{equation}
\kappa\left(  \bigcup_{t\geq s}G(t,B_{0})\right)  \leq C_{0}e^{-\alpha_{0}%
s},\quad\forall s\geq0.
\end{equation}
Taking $s_{1}=1$, we obtain
\begin{equation}
\kappa\left(  \bigcup_{t\geq s_{1}}G(t,B_{0})\right)  \leq C_{0}e^{-\alpha
_{0}s_{1}}. \label{eq_teorema_atractor-exp_de_15}%
\end{equation}
By \eqref{eq_teorema_atractor-exp_de_15}, from the definition of the measure
of noncompactness $\kappa$, we obtain that the set $\cup_{t\geq s_{1}%
}G(t,B_{0})$ is contained in a finite covering by sets of diameter $\leq
\delta$, where $\delta>C_{0}e^{-\alpha_{0}s_{1}}.$ By Jung's Theorem (see
\cite{DaGruKlee1963}), each set of diameter $\delta$ is contained in a closed
ball of diameter $r$, where $\frac{\delta}{2}\leq r\leq\delta.$ Therefore, we
can include $\cup_{t\geq s_{1}}G(t,B_{0})$ in a collection of closed balls of
radius $\overline{C}_{0}e^{-\alpha_{0}s_{1}}$, with $\overline{C}_{0}>C_{0}$.
Then, there exist $N_{1}\in\mathbb{N}$ and finitely many points ${y_{i}^{(1)}%
}_{i=1}^{N_{1}}\subset\underset{t\geq s_{1}}{\bigcup}\ G(t,B_{0})$ such that
\begin{equation}
\bigcup_{t\geq s_{1}}G(t,B_{0})\subset\bigcup_{i=1}^{N_{1}}\mathcal{O}\left(
y_{i}^{(1)},\overline{C}_{0}e^{-\alpha_{0}s_{1}}\right)  .
\end{equation}
Note that, for each $i$, $y_{i}^{(1)}\in\underset{t\geq s_{1}}{\bigcup
}\ G(t,B_{0})$. Therefore, there exist $x_{i}^{(1)}\in B_{0}$ and $t_{i}%
^{(1)}\geq s_{1}$ such that $y_{i}^{(1)}\in G(t_{i}^{(1)},x_{i}^{(1)})$, and
consequently,
\begin{equation}
\bigcup_{t\geq s_{1}}G(t,B_{0})\subset\underset{t\geq0}{\bigcup}\bigcup
_{i=1}^{N_{1}}\mathcal{O}\left(  G\big(t,G(s_{1},x_{i}^{(1)})\big),\varepsilon
_{1}\right)  ,
\end{equation}
where $\varepsilon_{1}:=\overline{C}_{0}e^{-\alpha_{0}s_{1}}$. This implies
that
\begin{equation}
d\left(  \bigcup_{{t\geq s_{1}}}G(t,B_{0}),\underset{t\geq0}{\bigcup}%
\bigcup_{i=1}^{N_{1}}\ G\big(t,G(s_{1},x_{i}^{(1)})\big)\right)
\leq\varepsilon_{1}.
\end{equation}
Proceeding inductively and taking $s_{m}=m$, there exist $x_{1}^{(m)}%
,x_{2}^{(m)},\ldots,x_{N_{m}}^{(m)}\in B_{0}$ such that
\begin{equation}
d\left(  \bigcup_{t\geq s_{m}}\ G(t,B_{0}),\underset{t\geq0}{\bigcup}%
\bigcup_{i=1}^{N_{m}}\ G\big(t,G(s_{m},x_{i}^{(m)})\big)\right)
\leq\varepsilon_{m}:=C_{0}e^{-\alpha_{0}s_{m}}.
\label{eq0-existenciaatractor expoencialdebil}%
\end{equation}
Let
\begin{equation}
\mathcal{A}^{\ast}:=\mathcal{A}\ \cup\ \overline{\mathcal{A}_{1}}%
,\qquad\text{where}\qquad\mathcal{A}_{1}=\underset{{\small m=1}%
}{\overset{\infty}{\bigcup}}\underset{t\geq0}{\bigcup}\bigcup_{i=1}^{N_{m}%
}G(t,G(s_{m},x_{i}^{(m)})).
\end{equation}
Let us show that $\mathcal{A}^{\ast}$ is weakly positively invariant.
Let $y\in\mathcal{A}_{1}$. Then there exist $t_{y}\geq0$, $m\in\mathbb{N}$,
$i\in{1,\ldots,N_{m}}$, and $z\in G(s_{m},x_{i}^{(m)})$ such that $y\in
G(t_{y},z)$. Consequently, there exists $\varphi\in\mathcal{R}$ such that
$y=\varphi(t_{y})$ and $\varphi(0)=z$. If $u\in\varphi([t_{y},+\infty))$, then
$u=\varphi(\tau)$ with $\tau\geq t_{y}$, and hence $u\in G(\tau,G(s_{m}%
,x_{i}^{(m)}))\subset\mathcal{A}_{1}.$ Therefore, $\varphi^{t_{y}}%
([0,+\infty))=\varphi([t_{y},+\infty))\subset\mathcal{A}_{1}$ and
$\varphi^{t_{y}}(0)=y.$ Moreover, by (H2), $\varphi^{t_{y}}\in\mathcal{R}$. It
follows that $\mathcal{A}_{1}$ is weakly positively invariant.
Now let $y\in\overline{\mathcal{A}_{1}}$. Then there exists a sequence
${y_{n}}\subset\mathcal{A}_{1}$ such that $y_{n}\rightarrow y$. Since
$\mathcal{A}_{1}$ is weakly positively invariant, for each $n\in\mathbb{N}$
there exists $\varphi_{n}\in\mathcal{R}$ such that $\varphi_{n}(0)=y_{n}\text{
and }\varphi_{n}([0,+\infty))\subset\mathcal{A}_{1}.$ Since $y_{n}\rightarrow
y$, by (H4) there exists a subsequence, still denoted by ${\varphi_{n}}$, and
a function $\varphi\in\mathcal{R}$ such that $\varphi_{n}(t)\rightarrow
\varphi(t)$ uniformly on compact subsets of $[0,+\infty)$ and $\varphi(0)=y.$
Moreover, for each $t\geq0$, we have $\varphi_{n}(t)\in\mathcal{A}_{1}$, and
since $\varphi_{n}(t)\rightarrow\varphi(t)$, we conclude that $\varphi
(t)\in\overline{\mathcal{A}_{1}}$. Therefore, $\varphi([0,+\infty
))\subset\overline{\mathcal{A}_{1}}\text{ and }\varphi(0)=y.$ Thus,
$\overline{\mathcal{A}_{1}}$ is weakly positively invariant.
Since it was previously proved that $\mathcal{A}$ is weakly positively
invariant, it follows that $\mathcal{A}^{\ast}=\mathcal{A}\cup\overline
{\mathcal{A}_{1}}$ is weakly positively invariant.
Let us now show that $\mathcal{A}^{\ast}$ exponentially attracts every bounded
subset $B\subset X$. Since $G$ has a bounded absorbing set $B_{0}$, there
exists a time $t_{0}>0$, depending on $B$, such that
\[
G(t,B)\subset B_{0}\quad\text{for all }t\geq t_{0},
\]
which implies
\[
\bigcup_{t\geq t_{0}+s}G(t,B)=\bigcup_{t\geq s}G(t+t_{0},B)\subset
\bigcup_{t\geq s}G(t,G(t_{0},B))\subset\bigcup_{t\geq s}G(t,B_{0}).
\]
Fix $s=m+\tau$, where $\tau\in\lbrack0,1)$. Then
\[
\bigcup_{t\geq s}G(t,B_{0})=\bigcup_{t\geq m+\tau}G(t,B_{0})\subset
\bigcup_{t\geq m}G(t,B_{0}),
\]
and hence
\begin{align}
d\left(  \bigcup_{t\geq t_{0}+s}G(t,B),\mathcal{A}^{\ast}\right)   &  \leq
d\left(  \bigcup_{t\geq m}G(t,B_{0}),\mathcal{A}^{\ast}\right) \nonumber\\
&  \leq d\left(  \bigcup_{t\geq m}G(t,B_{0}),\bigcup_{i=1}^{N_{m}}%
\bigcup_{t\geq0}G(t,G(m,x_{i}^{(m)}))\right)  .
\label{eq2-existenciaatractor expoencialdebil}%
\end{align}
Therefore, combining the estimates
\eqref{eq0-existenciaatractor expoencialdebil} and
\eqref{eq2-existenciaatractor expoencialdebil}, we obtain
\[
d\left(  \bigcup_{t\geq t_{0}+s}G(t,B),\mathcal{A}^{\ast}\right)  \leq
C_{0}e^{-\alpha_{0}m}\leq C_{0}e^{\alpha_{0}(1+t_{0})}e^{-\alpha_{0}(s+t_{0}%
)}.
\]
Finally, we prove that the set $\mathcal{A}^{\ast}$ is compact. Since
$\mathcal{A}$ is compact, it suffices to show that $\mathcal{A}_{1}$ is
relatively compact. Indeed, if $\mathcal{A}_{1}$ is relatively compact, then
$\overline{\mathcal{A}_{1}}$ is compact. Consequently, $\mathcal{A}^{\ast
}=\mathcal{A}\cup\overline{\mathcal{A}_{1}}$ is compact, since it is the
finite union of compact sets. To prove that $\mathcal{A}_{1}$ is relatively
compact, consider an arbitrary sequence
\[
\{y_{n}\}\subset\mathcal{A}_{1}=\underset{{\small m=1}}{\overset{\infty
}{\bigcup}}\underset{t\geq0}{\bigcup}\bigcup_{i=1}^{N_{m}}G(t,G(s_{m}%
,x_{i}^{(m)})).
\]
Consequently, for each $n\in\mathbb{N}$, there exist indices $m_{n}$, $t_{n}$,
and $1\leq i_{n}\leq N_{m_{n}}$ such that
\[
y_{n}\in G(t_{n},G(s_{m_{n}},x_{i_{n}}^{(m_{n})})).
\]
Next, we distinguish three possible cases.
\textbf{Case 1.} $t_{n}\rightarrow+\infty$ as $n\rightarrow\infty$. Let
$z_{n}\in G(s_{m_{n}},x_{i_{n}}^{(m_{n})})$ be such that $y_{n}\in
G(t_{n},z_{n})$. Since $\bigcup_{t\geq0}G(t,B)$ is bounded for every bounded
set $B$, we have $G(s_{m_{n}},x_{i_{n}}^{(m_{n})})\subset K_{0},$ where
$K_{0}$ is a bounded set. Since $\mathcal{A}$ attracts all bounded sets of
$X$, it follows that $d(G(t_{n},K_{0}),\mathcal{A})\rightarrow0.$ As $y_{n}\in
G(t_{n},K_{0})$, we obtain $d(y_{n},\mathcal{A})\rightarrow0.$ Hence, passing
to a subsequence if necessary, $y_{n}\rightarrow y_{0}\in\mathcal{A}.$
\textbf{Case 2.} $s_{m_{n}}\rightarrow+\infty$ as $n\rightarrow\infty$ and
$t_{n}$ is bounded. Let $z_{n}\in G(s_{m_{n}},x_{i_{n}}^{(m_{n})})$ be such
that $y_{n}\in G(t_{n},z_{n})$. Since $x_{i_{n}}^{(m_{n})}\in B_{0}$, we have
$z_{n}\in G(s_{m_{n}},B_{0}).$ Since $\mathcal{A}$ attracts bounded sets of
$X$, $d(G(t,B_{0}),\mathcal{A})\rightarrow0\text{ as }t\rightarrow\infty.$ As
$s_{m_{n}}\rightarrow\infty$, it follows that $d(G(s_{m_{n}},B_{0}%
),\mathcal{A})\rightarrow0,$ and hence $d(z_{n},\mathcal{A})\rightarrow0.$
Therefore, there exist $a_{n}\in\mathcal{A}$ such that $\rho(z_{n}%
,a_{n})\rightarrow0\text{ as }n\rightarrow\infty.$ Since $\mathcal{A}$ is
compact, there exists a subsequence ${a_{n_{k}}}$ such that $a_{n_{k}%
}\rightarrow a\in\mathcal{A}\text{ as }k\rightarrow\infty.$ Thus, $z_{n_{k}%
}\rightarrow a.$ Now, for each $k\in\mathbb{N}$, there exists $\varphi_{k}%
\in\mathcal{R}$ such that
\[
z_{n_{k}}=\varphi_{k}(0),\ y_{n_{k}}=\varphi_{k}(t_{n_{k}}).
\]
Since $z_{n_{k}}\rightarrow a$, by (H4) there exists a subsequence, which we
continue to denote by ${\varphi_{k}}$, and a function $\varphi\in\mathcal{R}$
such that $\varphi_{k}(t)\rightarrow\varphi(t)$ uniformly on compact subsets
of $[0,\infty)$. Moreover, since ${t_{n_{k}}}$ is bounded, we may assume that
$t_{n_{k}}\rightarrow t_{0}\geq0.$ Thus,%
\[
y_{n_{k}}=\varphi_{k}(t_{n_{k}})\rightarrow\varphi(t_{0}).
\]
\textbf{Case 3.} The sequences $\{{t_{n}\}}$ and $\{{s_{m_{n}}\}}$ are
bounded. We have $t_{n},s_{m_{n}}\leq N_{0}$ for some $N_{0}\geq\max_{n\geq
1}{N_{m_{n}}}$. Therefore, there exist $i_{n}\leq N_{0}$ such that
\[
y_{n}\in G(t_{n},G(s_{m_{n}},x_{i_{n}}^{(m_{n})})).
\]
Since there are only finitely many possible values of $s_{m_{n}}$ and $i_{n}$,
there exist $\overline{m}\in{s_{m_{n}}}$, $\overline{i}\in{i_{n}}$, and a
subsequence $\{{y_{n_{k}}\}}$ such that
\[
y_{n_{k}}\in G(t_{n_{k}},G(\overline{m},x_{\overline{i}}^{(\overline{m}%
)})),\qquad\forall n_{k}.
\]
By Lemma \ref{flujoINTERMEDIOestrictocompacto}, we know that $G(\overline
{m},x_{\overline{i}}^{(\overline{m})})$ is compact. Hence, $y_{n_{k}}\in
G(t_{n_{k}},z_{n_{k}})$, where $z_{n_{k}}\in G(\overline{m},x_{\overline{i}%
}^{(\overline{m})})$ is relatively compact. Therefore, passing to a
subsequence, we obtain $z_{n_{k}}\rightarrow z_{0}\in G(\overline
{m},x_{\overline{i}}^{(\overline{m})}),$ $t_{n_{k}}\rightarrow t_{0}.$ Since
$y_{n_{k}}=\varphi_{n_{k}}(t_{n_{k}})$, where $\varphi_{n_{k}}\in\mathcal{R}$
and $\varphi_{n_{k}}(0)=z_{n_{k}}$, property (H4) implies that $y_{n_{k}%
}\rightarrow y_{0}=\varphi(t_{0})$, where $\varphi\in\mathcal{R}$ and
$\varphi(0)=z_{0}$. Moreover,
\[
y_{0}\in G(t_{0},G(\overline{m},x_{\overline{i}}^{(\overline{m})}%
))\subset\mathcal{A}_{1}\subset\mathcal{A}^{\ast}.
\]
Therefore, the proof of the theorem is complete.
\end{proof}


\bigskip

We next present condition $C^{\ast}$, which was originally introduced for
continuous semigroups as a sufficient criterion for asymptotic compactness 
\cite{ZKYZ2017}. In the context of parabolic equations, the associated
dynamical system is naturally described by a semiflow defined on an
appropriate functional space. Within this framework, Condition $C^{\ast}$ is
used as a tool to obtain dissipativity estimates and to describe the
asymptotic behavior of the semiflow. We adapt this condition to the
framework of multivalued semiflows and formulate its definition in terms of
projections and norms in the phase space.



\begin{condicionCaux}
\label{cond:Cestrella}Let $X$ be a Banach space and let $G$ be a \textit{%
multivalued semiflow} on $X$. For every bounded set $B\subset X$, there
exist positive constants $t_{0},\,C$, and $\alpha$ such that, for every $%
\varepsilon>0$, there exists a finite-dimensional subspace $X_{1}\subset X$
satisfying 
\begin{equation*}
P\left( \underset{t\geq t_{0}}{\bigcup}G(t,B)\right) \text{ is bounded, }
\end{equation*}%
\begin{equation*}
\Vert(I-P)G(t,B)\Vert<Ce^{-\alpha t}+\varepsilon,\quad\text{for all }t\geq
t_{0}, 
\end{equation*}
where $P:X\rightarrow X_{1}$ is a bounded projection.
\end{condicionCaux}


\begin{theorem}
\label{condicionC*-implica-Expo-K-Dici}Let $X$ be a Banach space and let $G$
be a \textit{multivalued semiflow} on $X$ for which Condition \ref%
{cond:Cestrella} holds. Then, $G$ is a \textit{globally exponentially $\kappa
$-dissipative semiflow}.
\end{theorem}

\begin{proof}
By Condition \ref{cond:Cestrella}, for every bounded set $B\subset X$, there
exists $t_{0}>0$ such that
\[
P\left(  \underset{t\geq t_{0}}{\bigcup}G(t,B)\right)
\]
is bounded. Now, let $\epsilon>0$. We choose $T_{1}>t_{0}$ such that
$Ce^{-\alpha T_{1}}\leq\epsilon$. This, combined with the conclusions of
Lemmas \ref{propiedadesprincmedidanocompa} and
\ref{medidacompacidadyespaciobanac}, gives
\begin{align*}
\kappa\left(  \bigcup_{t\geq T_{1}}G(t,B)\right)   &  \leq\kappa\left(
P\left(  \bigcup_{t\geq T_{1}}G(t,B)\right)  \right)  +\kappa\left(
(I-P)\left(  \bigcup_{t\geq T_{1}}G(t,B)\right)  \right) \\
&  \leq\kappa\left(  (I-P)\left(  \bigcup_{t\geq T_{1}}G(t,B)\right)  \right)
\leq\kappa\left(  \mathcal{O}(0,Ce^{-\alpha T_{1}}+\varepsilon)\right) \\
&  =2Ce^{-\alpha T_{1}}+2\varepsilon\leq4\varepsilon.
\end{align*}
\end{proof}



\section{Application to reaction-diffusion equations}

In this section, we apply the abstract results developed above to the
reaction-diffusion equation \eqref{Eq-reaccion-difusion1}. We consider the
multivalued semiflows generated by its weak, strong, and regular solutions,
and establish the dissipativity and regularity properties required to apply
the abstract results. By means of spectral decompositions and estimates of
the high-frequency components, we prove the existence of exponential
attractors for the semiflows associated with weak and strong solutions, as
well as the existence of a weak exponential attractor for the semiflow of
regular solutions.

A relevant feature of these results is that no Lipschitz conditions on the
nonlinearity $f$, nor bounds on its derivative, are required, allowing us to
work under weaker assumptions than those considered in previous results.
This greater generality comes at the cost of not obtaining, in general,
estimates for the fractal dimension of the exponential attractors.

Let $\Omega\subset\mathbb{R}^{d}$, $d\geq1$, be a bounded domain with
sufficiently smooth boundary $\partial\Omega$. Let $H=L^{2}(\Omega)$ and $%
V=H_{0}^{1}\left( \Omega\right) $, and denote their norms by $\Vert
\cdot\Vert_{2}$ and $\Vert\cdot\Vert_{V}$, respectively. We also denote the
norm in $L^{p}(\Omega)$ by $\Vert\cdot\Vert_{p}$. With some abuse of
notation, we will also write $\Vert\cdot\Vert_{p}$ for the norm in the space 
$\left( L^{p}(\Omega)\right) ^{d}$. For $u\in V$ we will use the norm $%
\left\Vert u\right\Vert _{V}=\left\Vert \nabla u\right\Vert _{2}.$

We consider the problem 
\begin{equation}
\left\{ 
\begin{array}{l}
u_{t}-\Delta u+f(u)=g,\quad x\in\Omega,\ t>0, \\ 
u|_{\partial\Omega}=0, \\ 
u(0)=u_{0},%
\end{array}
\right.   \label{Eq-reaccion-difusion1}
\end{equation}
where 
\begin{equation}
g\in L^{2}(\Omega),   \label{condicion-para termino no homogeneo}
\end{equation}%
\begin{equation}
f\in C(\mathbb{R}),   \label{f-continua-en-R}
\end{equation}%
\begin{equation}
|f(u)|\leq C_{1}(1+|u|^{p-1}),\quad\forall u\in\mathbb{R}, 
\label{condicion-crecimiento}
\end{equation}%
\begin{equation}
f(u)u\geq\alpha\left\vert u\right\vert ^{p}-C_{2},\quad\forall u\in\mathbb{R}%
,   \label{condicon-disipacidad}
\end{equation}
with $C_{1},C_{2},\alpha>0$ and $p\geq2$.

Let $F(u)=\int_{0}^{u}f(s),ds$. From assumptions %
\eqref{condicion-crecimiento}--\eqref{condicon-disipacidad}, there exist
positive constants $D_{1}$ and $D_{2}$ such that 
\begin{equation}
|F(u)|\leq D_{1}\left( 1+|u|^{p}\right) ,\qquad F(u)\geq\frac{\alpha}{2p}%
|u|^{p}-D_{2},\quad\forall,u\in\mathbb{R}.   \label{consecuancia-par-F}
\end{equation}


\begin{definition}
A function 
\begin{equation*}
u\in L_{\mathrm{loc}}^{2}([0,+\infty);H_{0}^{1}(\Omega))\cap L_{\mathrm{loc}%
}^{p}([0,+\infty);L^{p}(\Omega))\cap L_{\mathrm{loc}}^{\infty}([0,+\infty
);L^{2}(\Omega)) 
\end{equation*}
is called a weak solution of \eqref{Eq-reaccion-difusion1} on $[0,+\infty)$
if, for every $T>0$, $v\in H_{0}^{1}(\Omega)\cap L^{p}(\Omega)$ and $\eta\in
C_{0}^{\infty}(0,T)$, it satisfies 
\begin{equation}
\int_{0}^{T}(u,v)\eta_{t}dt-\int_{0}^{T}\big((\nabla u,\nabla
v)+(f(u),v)-(g,v)\big)\eta dt=0.   \label{solucion-imntegral-debil}
\end{equation}
\end{definition}

\begin{remark}
\label{PropWeakSol}Under assumptions \eqref{condicion-para termino no
homogeneo}--\eqref{condicon-disipacidad}, the existence of a weak solution
(possibly non-unique) satisfying the above definition is guaranteed for
every initial datum $u_{0}\in L^{2}(\Omega)$. This result is obtained by
means of the Galerkin method; see \cite[p.283, Theorem 3.1]{CV2002}.
Moreover, every weak solution obtained in this way belongs to $%
C([0,+\infty);L^{2}(\Omega))$, and its time derivative satisfies 
\begin{equation*}
u_{t}\in L_{\mathrm{loc}}^{2}([0,+\infty);H^{-1}(\Omega))+L_{\mathrm{loc}%
}^{p^{\prime}}([0,+\infty);L^{p^{\prime}}(\Omega)), 
\end{equation*}
where $p^{\prime}$ denotes the conjugate exponent of $p$. Moreover, the
function $\left\Vert u(t)\right\Vert ^{2}$ is absolutely continuous on every
interval $[0,T]$ and 
\begin{equation*}
\frac{d}{dt}\left\Vert u(t)\right\Vert ^{2}=2(u_{t},u)\text{ for a.a. }t. 
\end{equation*}
For more details, see \cite[p.285, Proposition 3.1]{CV2002}.
\end{remark}

We define the set 
\begin{equation}
K^{+}=\{{u(\cdot):u(\cdot)\text{ is a weak solution of %
\eqref{Eq-reaccion-difusion1}\}}}  \notag
\end{equation}
and the map $G:\mathbb{R}^{+}\times L^{2}(\Omega)\rightarrow P(L^{2}(\Omega))
$ by 
\begin{equation*}
G(t,u_{0})=\{u(t):u(\cdot)\in K^{+},\ u(0)=u_{0}\}. 
\end{equation*}

We observe that, in light of Lemmas 3 and 15 of \cite{KV06} (see also \cite[%
Theorems 3.11 and 3.18]{KMV08}), hypotheses (H1)--(H4) are satisfied for $%
K^{+}$. Therefore, by Lemma \ref{existenciadem-flujoestricto}, $G$ is a
strict multivalued semiflow.



\begin{theorem}
\label{existenciaatractorglobalsolucionesdebiles}\cite[Theorem 28]%
{KapVal2009} If \eqref{condicion-para termino no homogeneo}-%
\eqref{condicon-disipacidad} are satisfied, then the multivalued semiflow $G$
generated by \eqref{Eq-reaccion-difusion1} possesses a compact, invariant,
and connected global attractor $\mathcal{A}$.
\end{theorem}


\begin{definition}
A function 
\begin{equation*}
u\in L_{\mathrm{loc}}^{2}([0,+\infty);H_{0}^{1}(\Omega))\cap L_{\mathrm{loc}%
}^{p}([0,+\infty);L^{p}(\Omega))\cap L_{\mathrm{loc}}^{\infty}([0,+\infty
);L^{2}(\Omega)) 
\end{equation*}
is said to be a regular solution of \eqref{Eq-reaccion-difusion1} on $%
[0,+\infty)$ if, for every $T>0$, $v\in H_{0}^{1}(\Omega)\cap L^{p}(\Omega)$
and $\eta\in C_{0}^{\infty}(0,T)$, it satisfies %
\eqref{solucion-imntegral-debil} and, in addition, 
\begin{equation*}
u\in L^{\infty}(\varepsilon,T;H_{0}^{1}(\Omega)),\qquad u_{t}\in
L^{2}(\varepsilon,T;L^{2}(\Omega)), 
\end{equation*}
for every $0<\varepsilon<T$.
\end{definition}

\begin{remark}
\label{obs-existencia-solucion-regular} In \cite{KKV14}, it is assumed that $%
g\in L^{2}(\Omega)$ and that the exponent $p$ satisfies the condition 
\begin{equation}
p\leq\frac{2d-2}{d-2},\qquad\text{if }d\geq3.   \label{exponente-critico}
\end{equation}
Under these assumptions, for every $u_{0}\in L^{2}(\Omega)$, there exists at
least one regular solution $u(\cdot)$ of \eqref{Eq-reaccion-difusion1} such
that $u(0)=u_{0}$; see \cite[Theorem 22]{KKV14}. In \cite{KKV14}, the result
is stated for the particular case where $d=3$, but the proof works for any $%
d\geq1.$ We also observe, see e.g. \cite{HB2010}, that (\ref%
{exponente-critico}) implies the embeddings%
\begin{equation}
H_{0}^{1}(\Omega)\subset L^{\frac{2d}{d-2}}(\Omega)\subset L^{p}(\Omega). 
\label{H1enLp}
\end{equation}
\end{remark}

We define the set 
\begin{equation*}
K_{r}^{+}=\{u(\cdot):u(\cdot)\text{ is a regular solution of %
\eqref{Eq-reaccion-difusion1}}\} 
\end{equation*}
and the map $G_{r}:\mathbb{R}^{+}\times L^{2}(\Omega)\rightarrow
P(L^{2}(\Omega))$ by 
\begin{equation*}
G_{r}(t,u_{0})=\{u(t):u(\cdot)\in K_{r}^{+},\ u(0)=u_{0}\}. 
\end{equation*}

Under assumptions \eqref{condicion-para termino no homogeneo}--%
\eqref{condicon-disipacidad} and (\ref{exponente-critico}), the set $%
K_{r}^{+}$ satisfies conditions (H1)--(H2), and hence, by Lemma \ref%
{existenciadem-flujoestricto}, $G_{r}$ is a multivalued semiflow. Moreover, $%
K_{r}^{+}$ satisfies (H4); see \cite[Corollary 26]{KKV14}.

\begin{theorem}
\label{ExistAttrGr}\cite[Theorem 29]{KKV14} Under assumptions %
\eqref{condicion-para termino no homogeneo}--\eqref{condicon-disipacidad}
and (\ref{exponente-critico}), the multivalued semiflow $G_{r}$ possesses a
global attractor $\mathcal{A}_{r}$, which is compact in $H_{0}^{1}(\Omega).$
\end{theorem}


Regarding the forcing term $g$, we introduce the condition 
\begin{equation}  \label{termino_forzamiento_g}
g\in L^{s}\left( \Omega\right) \text{ with }s>\frac{d}{2}\text{ if }d\geq4
\end{equation}
In \cite{CKV2025}, it was shown that, under hypotheses %
\eqref{f-continua-en-R}--\eqref{condicon-disipacidad} and the regularity
condition on $g$ given by \eqref{termino_forzamiento_g}, every weak solution
of the problem \eqref{Eq-reaccion-difusion1} belongs instantaneously to $%
L^{\infty}(\Omega)$ with respect to the spatial variable. Moreover, it was
proved that every weak solution is a regular solution.


\begin{lemma}
\label{lema-soluciondebil-es-regular}\cite[Lemma 4.1]{CKV2025} Under
assumptions \eqref{condicion-para termino no homogeneo}--%
\eqref{condicon-disipacidad}, any weak solution of the problem %
\eqref{Eq-reaccion-difusion1} satisfying \eqref{termino_forzamiento_g} is
also a regular solution.
\end{lemma}


The following result provides a uniform $L^{\infty}(\Omega)$ bound for weak
solutions, which will be a fundamental tool in what follows.

\begin{theorem}
\label{Teorema-acotamiento-en L-infinito}\cite[Theorem 3.1]{CKV2025} Let $u$
be a weak solution of \eqref{Eq-reaccion-difusion1} such that 
\begin{equation*}
\sup_{s\geq t_{1}}\Vert u(s)\Vert_{2}<\infty. 
\end{equation*}
Suppose that 
\begin{equation*}
g\in L^{s}(\Omega)\text{ for }s>\frac{d}{2}\text{ if }d\geq2,\quad \text{and}%
\quad g\in L^{1}(\Omega)\text{ if }d=1. 
\end{equation*}
and that \eqref{f-continua-en-R}--\eqref{condicon-disipacidad} are
satisfied. Then, for every $\tau>0$, there exists a constant $D(\tau)$ such
that, for every $t\geq t_{1}+\tau$, $u(t)\in L^{\infty}(\Omega)$ and 
\begin{equation*}
\Vert u(t)\Vert_{\infty}\leq D(\tau)\left( \sup_{s\geq t_{1}}\Vert
u(s)\Vert_{2}+1\right) . 
\end{equation*}
\end{theorem}



\begin{theorem}
\label{existencia-conjunto absorvente-ec-reac-dif} If conditions %
\eqref{condicion-para termino no homogeneo}--\eqref{condicon-disipacidad}
and \eqref{termino_forzamiento_g} are satisfied, then the semiflow $G$
generated by the weak solutions of \eqref{Eq-reaccion-difusion1} admits a
bounded absorbing set in $L^{p}(\Omega)$ and in $H_{0}^{1}(\Omega)$. More
precisely, for every bounded set $B\subset L^{2}(\Omega)$, there exists a
positive constant $T$, depending only on the $L^{2}$-norm of $B$, such that 
\begin{equation*}
\Vert u(t)\Vert_{p}\leq M,\ \Vert u(t)\Vert_{V}\leq M, 
\end{equation*}
for all $u_{0}\in B$ and all $t\geq T,$ where $M$ is a positive constant
independent of the set $B$, and $u\in K^{+}$ with $u(0)=u_{0}$.
\end{theorem}


\begin{proof}
Multiplying \eqref{Eq-reaccion-difusion1} by $u$ and using Remark
\ref{PropWeakSol}, we obtain
\begin{equation}
\frac{1}{2}\frac{d}{dt}\Vert u\Vert_{2}^{2}+\Vert\nabla u\Vert_{2}^{2}%
+\int_{\Omega}f(u)u\,dx=\int_{\Omega}gu\,dx.
\label{eq1-estima-reac-dif-absor-regular}%
\end{equation}
Applying H\"{o}lder's inequality, we have
\[
\int_{\Omega}gu\,dx\leq\Vert g\Vert_{2}\Vert u\Vert_{2}.
\]
By Poincar\'{e}'s inequality, there exists a constant $C_{P}>0$ such that
$\Vert u\Vert_{2}\leq C_{P}\Vert\nabla u\Vert_{2}$. Therefore,
\[
\int_{\Omega}gu\,dx\leq C_{P}\Vert g\Vert_{2}\Vert\nabla u\Vert_{2}.
\]
Applying Young's inequality, we obtain
\begin{equation}
\int_{\Omega}gu\,dx\leq\frac{1}{2}\Vert\nabla u\Vert_{2}^{2}+\frac{1}{2}%
C_{p}^{2}\Vert g\Vert_{2}^{2}.
\label{eq2-estima-para-g-reac-dif-absor-regular}%
\end{equation}
Substituting \eqref{eq2-estima-para-g-reac-dif-absor-regular} into
\eqref{eq1-estima-reac-dif-absor-regular} and using
\eqref{condicon-disipacidad}, we obtain
\begin{equation}
\frac{d}{dt}\left\Vert u\right\Vert _{2}^{2}+\left\Vert \nabla u\right\Vert
_{2}^{2}+2\alpha\left\Vert u\right\Vert _{p}^{p}\leq K_{1}\left(  1+\left\Vert
g\right\Vert _{2}^{2}\right)  ,
\label{eq4-estima-para-f-reac-dif-absor-regular}%
\end{equation}
where $K_{1}>0$. Integrating the above inequality over $\left(  t,t+1\right)
$ and using \eqref{consecuancia-par-F}, we obtain
\begin{align}
\int_{t}^{t+1}\left(  \left\Vert \nabla u\right\Vert _{2}^{2}+2\int_{\Omega
}F\left(  u\right)  dx\right)  dt  &  \leq\int_{t}^{t+1}\left(  \left\Vert
\nabla u\right\Vert _{2}^{2}+2D_{1}\int_{\Omega}\left(  1+\left\vert
u\right\vert ^{p}\right)  dx\right)
dt\label{eq9-esttimaciones-para-F-Y _u-en-H1}\\
&  \leq K_{2}\left(  1+\left\Vert g\right\Vert _{2}^{2}+\left\Vert u\left(
t\right)  \right\Vert _{2}^{2}\right)  ,\nonumber
\end{align}
where $K_{2}>0$. Also, using $\lambda_{1}\Vert u\Vert_{2}^{2}\leq\Vert\nabla
u\Vert_{2}^{2}$, it follows from
\eqref{eq4-estima-para-f-reac-dif-absor-regular} that
\begin{equation}
\frac{d}{dt}\Vert u\Vert_{2}^{2}+\lambda_{1}\Vert u\Vert_{2}^{2}\leq
K_{1}(1+\Vert g\Vert_{2}^{2}).
\label{eq5-estima-para-f-reac-dif-absor-regular}%
\end{equation}
and, by Gronwall's Lemma, there exist $T_{0}>0$ and $\rho_{0}>0$ independent
of the initial condition such that
\begin{equation}
\Vert u(t)\Vert_{2}^{2}\leq\rho_{0},\quad\text{ for all }t\geq T_{0}.
\label{eq6-acotamiento-normaenL2-sol-regular}%
\end{equation}
Therefore, it follows from \eqref{eq9-esttimaciones-para-F-Y _u-en-H1} and
\eqref{eq6-acotamiento-normaenL2-sol-regular} that, for all $t\geq T_{0}$,
\begin{equation}
\int_{t}^{t+1}\left(  \Vert\nabla u(s)\Vert_{2}^{2}+2\int_{\Omega
}F(u(s))\right)  ds\leq K_{2}\left(  1+\Vert g\Vert_{2}^{2}+\rho_{0}%
^{2}\right)  . \label{eq7-estimacion-integral-para lemauniforG-regular}%
\end{equation}
It follows from Theorem \ref{Teorema-acotamiento-en L-infinito} that $u\in
L^{\infty}(\varepsilon,T;L^{\infty}(\Omega))$ for all $0<\varepsilon<T$.
Hence, by (25) we deduce that $f\left(  u\right)  \in L^{\infty}%
(\varepsilon,T;L^{\infty}(\Omega))\subset L^{2}(\varepsilon,T;L^{2}(\Omega))$
as well. Also, by Lemma \ref{lema-soluciondebil-es-regular} we know that $u$
is a regular soluton, so $u_{t}\in L^{2}(\varepsilon,T;L^{2}(\Omega))$ for all
$0<\varepsilon<T$. Hence, the equality $\Delta u=u_{t}-f\left(  u\right)  -g$
implies that $u\in L^{2}(\varepsilon,T;D\left(  A\right)  )$. Thus, standard
results (see \cite[p.102]{SY2002}) give%
\[
\frac{d}{dt}\Vert\nabla u\Vert_{2}^{2}=2\left(  -\Delta u,u_{t}\right)  \text{
for a.a. }t>0.
\]
On the other hand, it is not difficult to obtain via regularization that%
\[
\frac{d}{dt}\int_{\Omega}F\left(  u\left(  t\right)  \right)  dx=\left(
f\left(  u\left(  t\right)  \right)  ,u_{t}\right)  \text{ for a.a. }t>0.
\]
Then, multiplying \eqref{Eq-reaccion-difusion1} by $u_{t}$ and integrating
over $\Omega$, we obtain
\begin{equation}
\Vert u_{t}\Vert_{2}^{2}+\frac{1}{2}\frac{d}{dt}\Vert\nabla u\Vert_{2}%
^{2}+\frac{d}{dt}\int_{\Omega}F(u)dx=(g,u_{t}).
\label{eq-conjunto_absorbente-multi_u_t}%
\end{equation}
Applying H\"{o}lder's and Young's inequalities again, we obtain
\[
(g,u_{t})\leq\frac{1}{2}\Vert u_{t}\Vert_{2}^{2}+\frac{1}{2}\Vert g\Vert
_{2}^{2}.
\]
Consequently,
\begin{equation}
\frac{d}{dt}\left(  \Vert\nabla u\Vert_{2}^{2}+2\int_{\Omega}F(u)dx\right)
\leq\Vert g\Vert_{2}^{2}.
\label{eq8-estimacion-derivada-para lemauniforG-regular}%
\end{equation}
Combining estimates \eqref{eq7-estimacion-integral-para lemauniforG-regular}
and \ref{eq8-estimacion-derivada-para lemauniforG-regular} and applying the
uniform Gronwall lemma (see \cite[Lemma 1.1]{Temam1997}), we deduce that, for
$t\geq T_{0}+1$,
\[
2\int_{\Omega}F\left(  u\right)  dx+\left\Vert \nabla u\right\Vert _{2}%
^{2}\leq M_{1},
\]
where $M_{1}>0$ is a positive constant independent of the bounded set
$B\subset L^{2}(\Omega)$. Finally, using \eqref{consecuancia-par-F}, we deduce
that there exists $M_{2}>0$ such that
\[
\int_{\Omega}\left\vert u\right\vert ^{p}dx\leq M_{2},\quad\Vert u\Vert
_{V}^{2}\leq M_{2},
\]
for all $t\geq T_{0}+1$. Therefore, the semiflow $G$ possesses a bounded
absorbing set in $L^{p}(\Omega)$ and in $H_{0}^{1}(\Omega)$.
\end{proof}


\begin{remark}
The above result extends Theorem 22 of \cite{KV06} to the case in which the
restriction (\ref{exponente-critico}) is not imposed.
\end{remark}


\begin{definition}
A function 
\begin{equation*}
u\in L_{\mathrm{loc}}^{2}((0,+\infty);H_{0}^{1}(\Omega))\cap L_{\mathrm{loc}%
}^{p}([0,+\infty);L^{p}(\Omega))\cap L_{\mathrm{loc}}^{\infty}([0,+\infty
);L^{2}(\Omega)) 
\end{equation*}
is called a strong solution of \eqref{Eq-reaccion-difusion1} on $(0,+\infty)$
if, for every $T>0$, $v\in H_{0}^{1}(\Omega)\cap L^{p}(\Omega)$ and $\eta\in
C_{0}^{\infty}(0,T)$, it satisfies \eqref{solucion-imntegral-debil} and, in
addition, 
\begin{equation*}
u\in L^{\infty}(0,T;H_{0}^{1}(\Omega)),\ u_{t}\in L^{2}(0,T;L^{2}(\Omega)), 
\end{equation*}
for every $T>0$.
\end{definition}

In Lemma \ref{existencia-solucion-fuerte}, it is shown, under assumptions %
\eqref{condicion-para termino no homogeneo}-\eqref{condicon-disipacidad} and
(\ref{exponente-critico}), that for $u_{0}\in H_{0}^{1}(\Omega)$ there
exists at least one strong solution $u(\cdot)$ of %
\eqref{Eq-reaccion-difusion1} such that $u(0)=u_{0}$. This generalizes the
previous result in Lemma 15 of \cite{KKV14}, given for the case when $d=3.$

We define the set 
\begin{equation*}
K_{s}^{+}=\{u(\cdot):u(\cdot)\text{ is a strong solution of %
\eqref{Eq-reaccion-difusion1}}\} 
\end{equation*}
and the map $G_{s}:\mathbb{R}^{+}\times H_{0}^{1}(\Omega)\rightarrow
P(H_{0}^{1}(\Omega))$ by 
\begin{equation*}
G_{s}(t,u_{0})=\{u(t):u(\cdot)\in K_{s}^{+},\ u(0)=u_{0}\}. 
\end{equation*}


The set $K_{s}^{+}$ satisfies $\left( H1\right) -\left( H3\right) $ \cite%
{KKV14}. From Lemmas \ref{existenciadem-flujoestricto} and \ref%
{flujoINTERMEDIOestrictograficacerrada}, it follows that the semiflow $G_{s}$
is strict and upper semicontinuous. Condition $(H4)$ follows from \cite[%
Lemma 10]{KKV14}. Hence, by Lemma \ref{flujoINTERMEDIOestrictocompacto} $%
G_{s}$ is compact-valued.


Assuming that the initial datum belongs to $H_{0}^{1}(\Omega)$, it is
possible to obtain the existence of solutions of problem %
\eqref{Eq-reaccion-difusion1} with higher regularity.

\begin{lemma}
\label{existencia-solucion-fuerte} Suppose that conditions %
\eqref{condicion-para termino no homogeneo}--\eqref{condicon-disipacidad}
and \eqref{exponente-critico} are satisfied. Then, for every $u_{0}\in
H_{0}^{1}\left( \Omega\right) $, there exists at least one strong solution
of problem \eqref{Eq-reaccion-difusion1}. Moreover, 
\begin{equation*}
u\in C([0,+\infty);H_{0}^{1}(\Omega)) 
\end{equation*}
and there exist positive constants $R_{1}$ and $R_{2}$ independent of time
such that 
\begin{equation}
\Vert u(t)\Vert_{V}^{2}\leq R_{1}\bigl(1+\Vert u_{0}\Vert_{V}^{p}\bigr)%
,\quad\forall t\geq0,   \label{eq-regularidad-sol-fuerte1}
\end{equation}
\begin{equation}
\int_{0}^{+\infty}\Vert u_{t}(s)\Vert_{2}^{2}\,ds\leq R_{2}\bigl(1+\Vert
u_{0}\Vert_{V}^{p}\bigr).   \label{eq-regularidad-sol-fuerte2}
\end{equation}
\end{lemma}


\begin{proof}
Following \cite[p.281]{CV2002}, we consider the Galerkin approximations
associated with the basis of eigenfunctions $\{w_{j}(x),\,j\in\mathbb{N}\}$ of
the Laplace operator with Dirichlet boundary conditions. Let $X_{m}%
=\operatorname{span}\{w_{1},\dots,w_{m}\}$ and let $P_{m}$ be the orthogonal
projection of $L^{2}(\Omega)$ onto $X_{m}$. Then, $u_{m}(t,x)=\sum_{j=1}%
^{m}a_{j,m}(t)\,w_{j}(x)$ will be a solution of the system of ordinary
differential equations
\begin{equation}%
\begin{cases}
\dfrac{du_{m}}{dt}=P_{m}\Delta u_{m}-P_{m}f(u_{m})+P_{m}g, & t>0,\\[1mm]%
u_{m}(0)=P_{m}u_{0}. &
\end{cases}
\label{galerkin}%
\end{equation}
It is shown in \cite[p.284]{CV2002} that, passing to a subsequence if
necessary, $u_{m}$ converges to a weak solution $u$ of problem
\eqref{Eq-reaccion-difusion1} weakly star in $L^{\infty}(0,T;H_{0}^{1}%
(\Omega))$, weakly in $L^{p}(0,T;L^{p}(\Omega))$ and weakly in $L^{2}%
(0,T;H_{0}^{1}(\Omega))$, for every $T>0$. Moreover, $u_{mt}$ converges to
$u_{t}$ weakly in $L^{\frac{p}{p-1}}(0,T;H^{-r}(\Omega))$, for some $r>0$.
Multiplying \eqref{galerkin} by $u_{mt}$ in $L^{2}(\Omega)$, we obtain
\[
\frac{d}{dt}\Big(\Vert u_{m}\Vert_{V}^{2}+2(F(u_{m}),1)-2(g,u_{m})\Big)+2\Vert
u_{m,t}\Vert_{2}^{2}=0.
\]
Integrating over the interval $(0,t)$, with $t\in\lbrack0,T]$, we obtain
\begin{align}
&  \Vert u_{m}(t)\Vert_{V}^{2}+2(F(u_{m}(t)),1)-2(g,u_{m}(t))+2\int_{0}%
^{t}\Vert u_{ms}(s)\Vert_{2}^{2}\ ds\label{energy-int}\\
&  =\Vert u_{m}(0)\Vert_{V}^{2}+2(F(u_{m}(0)),1)-2(g,u_{m}(0))\nonumber
\end{align}
Now, from (\ref{consecuancia-par-F}) there exist constants $K_{1},K_{2}>0$
such that
\begin{equation}
2(F(u_{m}(t)),1)\geq K_{1}\Vert u_{m}(t)\Vert_{p}^{p}-K_{2}|\Omega|.
\label{eq-consecuancia-para-F-1}%
\end{equation}
Moreover, from the assumptions $g\in L^{2}(\Omega)$ and by H\"{o}lder's,
Young's, and Poincar\'{e}'s inequalities, there exists $C_{p}>0$ such that
\begin{equation}
2(g,u_{m}(t))\leq2\Vert g\Vert_{2}\Vert u_{m}(t)\Vert_{2}\leq\frac{1}{2}\Vert
u_{m}(t)\Vert_{V}^{2}+2C_{p}^{2}\Vert g\Vert_{2}^{2}.
\label{eq-consecuancia-para-g-1}%
\end{equation}
Substituting \eqref{eq-consecuancia-para-F-1} and
\eqref{eq-consecuancia-para-g-1} into \eqref{energy-int} and using
(\ref{consecuancia-par-F}) ans the embedding $H_{0}^{1}(\Omega)\subset
L^{p}(\Omega)$, we obtain
\[
\frac{1}{2}\Vert u_{m}(t)\Vert_{V}^{2}+2\int_{0}^{t}\Vert u_{ms}(s)\Vert
_{2}^{2}\,ds\leq K_{3}\Big(1+\Vert u_{m}(0)\Vert_{V}^{p}\Big),
\]
where $K_{3}>0$ is independent of $m$ and $t$. Due to the choice of the
special basis, we have $u_{m}(0)=P_{m}u_{0}\rightarrow u_{0}$ in $H_{0}%
^{1}(\Omega).$ Consequently, there exists a constant $K_{4}>0$ such that
\begin{equation}
\int_{0}^{t}\Vert u_{s}(s)\Vert_{2}^{2}\,ds\leq\liminf_{m\rightarrow\infty
}\int_{0}^{t}\Vert u_{ms}(s)\Vert_{2}^{2}\,ds\leq K_{4}\Big(1+\Vert u_{0}%
\Vert_{V}^{p}\Big),\qquad\forall t\geq0. \label{ut-bound}%
\end{equation}
Thus, \eqref{eq-regularidad-sol-fuerte2} holds and $u_{mt}\rightarrow u_{t}$
weakly in $L^{2}(0,T;L^{2}(\Omega)).$ Hence, by the Ascoli--Arzel\`{a}~
theorem, $\{u_{m}\}$ is precompact in $C([0,T];L^{2}(\Omega))$ and therefore
$u_{m}\rightarrow u$ in the space $C([0,T];L^{2}(\Omega))$. On the other hand,
for every $t\geq0$, extracting a subsequence, $u_{m_{n}}(t)\rightarrow a$
weakly in $H_{0}^{1}(\Omega)$. But $u_{m_{n}}(t)\rightarrow u(t)$ in
$L^{2}(\Omega)$, so $a=u(t)$ and
\[
\Vert u(t)\Vert_{V}^{2}\leq\liminf\Vert u_{m_{n}}(t)\Vert_{V}^{2}\leq
K_{4}\left(  1+\Vert u_{0}\Vert_{V}^{p}\right)  ,
\]
so that \eqref{eq-regularidad-sol-fuerte1} holds. Since $u\in L^{\infty
}(0,T;H_{0}^{1}(\Omega))\cap C([0,T];L^{2}(\Omega)),$ it follows that $u\in
C([0,T];H_{0w}^{1}(\Omega)),$ where $H_{0w}^{1}(\Omega)$ denotes the space
$H_{0}^{1}(\Omega)$ endowed with the weak topology (see \cite[p.264, Lemma
1.4]{Temam}). Moreover, from the assumption $u\in L^{\infty}(0,T;H_{0}%
^{1}(\Omega))$ and \eqref{exponente-critico}, it follows that $f(u)\in
L^{2}(0,T;L^{2}(\Omega)).$ If $d\leq2$, this follows from the embedding
$H_{0}^{1}(\Omega)\subset L^{q}(\Omega)$ for every $q<\infty$. Then, the
equation $\Delta u=u_{t}+f(u)-g,$ and
\eqref{condicion-para termino no homogeneo},
\eqref{eq-regularidad-sol-fuerte1} and \eqref{eq-regularidad-sol-fuerte2}
imply that $u\in L_{\mathrm{loc}}^{2}\!\left(  0,\infty;H^{2}(\Omega)\cap
H_{0}^{1}(\Omega)\right)  .$ Consequently, by the classical regularity results
for evolution equations (see, for example, \cite[p.~102]{SY2002}), we conclude
that
\[
u\in C([0,\infty);H_{0}^{1}(\Omega)).
\]
This completes the proof.
\end{proof}




\begin{remark}
As said before, the previous lemma extends Lemma 15 of \cite{KKV14} to the
case $d\neq3$.
\end{remark}


We recall also the theorem given in \cite[Theorem 43]{KKV14} about the
existence of the global attractor. Again, although in \cite{KKV14} the
particular case $d=3$ is considered, the result is valid for any $d\geq1.$

\begin{theorem}
Under assumptions \eqref{condicion-para termino no homogeneo}--%
\eqref{condicon-disipacidad} and (\ref{exponente-critico}), the multivalued
semiflow possesses a global compact invariant attractor $\mathcal{A}_{s}.$
Moreover, $\mathcal{A}_{s}=\mathcal{A}_{r}$, where $\mathcal{A}_{r}$ is the
global attractor of the semiflow $G_{r}$ given in Theorem \ref{ExistAttrGr}.
\end{theorem}

We finish this section with two auxiliary lemmas.

\begin{lemma}
\label{BoundedLp} Let $B_{0}$ be a bounded set in $L^{p}\left( \Omega\right) 
$. Then the set $K_{0}=\cup_{m\geq1}\left( I-P_{m}\right) B_{0}$ is bounded
in $L^{p}\left( \Omega\right) .$
\end{lemma}

\begin{proof}
If $K_{0}$ were unbounded, there would exist a sequence $y_{m_{k}}%
=(I-P_{m_{k}})u_{m_{k}}$, $u_{m_{k}}\in B_{0}$, $m_{k}\rightarrow\infty$, such
that, $\left\Vert y_{m_{k}}\right\Vert _{p}\rightarrow\infty$. Since
$\{u_{m_{k}}\}$ is bounded, up to a subsequence qe have that $u_{m_{k}%
}\rightarrow u_{0}$ weakly in $L^{p}\left(  \Omega\right)  $. Since $\Omega$
has a smooth boundary and we have chosen the basis of the eigenfunctions of
$-\Delta$, the argument given in \cite[p. 224]{Robinson2001} implies that
$P_{m_{k}}u_{m_{k}}\rightarrow u_{0}$ weakly in $L^{p}\left(  \Omega\right)
$. Hence, $\{P_{m_{k}}u_{m_{k}}\}$, $\{u_{m_{k}}\}$ are bounded in
$L^{p}\left(  \Omega\right)  $, which implies that $\{(I-P_{m_{k}})u_{m_{k}%
}\}$ is bounded as well. This is a contradiction, so the set $K_{0}$ is
bounded in $L^{p}\left(  \Omega\right)  .$
\end{proof}


\begin{lemma}
\label{regularidad_solucion-debil} Assume that conditions %
\eqref{condicion-para termino no homogeneo}--\eqref{condicon-disipacidad}
and \eqref{exponente-critico} hold. Then any strong solution of problem %
\eqref{Eq-reaccion-difusion1} satisfies \eqref{eq-regularidad-sol-fuerte1}--%
\eqref{eq-regularidad-sol-fuerte2}.
\end{lemma}

\begin{proof}
By \eqref{condicion-crecimiento} and the continuous embeddings $H_{0}%
^{1}(\Omega)\subset L^{\frac{2d}{d-2}}(\Omega)\subset L^{2p-2}(\Omega)$ (as
$2p-2\leq\frac{2d}{d-2}$), we have
\begin{align}
\int_{\Omega}(f(u(t)))^{2}dx  &  \leq C_{1}\int_{\Omega}\left(  1+\left\vert
u\left(  t\right)  \right\vert ^{p-1}\right)  ^{2}dx\label{IneqfuL2}\\
&  \leq C_{4}(1+\left\Vert u\left(  t\right)  \right\Vert _{2p-2}^{2p-2}) \leq
C_{5}(1+\left\Vert u\left(  t\right)  \right\Vert _{V}^{2p-2}).\nonumber
\end{align}
Since $u\in L^{\infty}(0,T;H_{0}^{1}(\Omega))$, we infer that $f\left(
u\right)  \in L^{2}(0,T;L^{2}(\Omega))$. Hence, by the argument given to
justify \eqref{eq-conjunto_absorbente-multi_u_t}, we obtain that the
calculations in the proof of Lemma \ref{existencia-solucion-fuerte} are valid
for any strong solution. Thus, estimates
\eqref{eq-regularidad-sol-fuerte1}--\eqref{eq-regularidad-sol-fuerte2} follow.
\end{proof}



\subsection{Existence of an exponential attractor for the semiflow of weak
solutions}

We establish the existence of an exponential attractor for the multivalued
semiflow $G$ generated by the weak solutions of the reaction-diffusion
problem \eqref{Eq-reaccion-difusion1}. To this end, we verify Condition \ref%
{cond:Cestrella} by means of a spectral decomposition of the solutions and
derive an exponential estimate for the high-frequency component. This allows
us to apply the abstract results established in the previous sections and
conclude that $G$ possesses an exponential attractor. \medskip


\begin{theorem}
\label{Teorema-existencia-atractor-expoencial-Ec-Reac-Difu} Let $G$ be the
multivalued semiflow generated by the weak solutions of problem %
\eqref{Eq-reaccion-difusion1}. Assume that conditions \eqref{condicion-para
termino no homogeneo}--\eqref{condicon-disipacidad} and %
\eqref{termino_forzamiento_g} are satisfied. Then $G$ possesses an
exponential attractor.
\end{theorem}

\begin{proof}
By Theorem \ref{existenciaatractorglobalsolucionesdebiles}, the semiflow $G$
generated by the weak solutions is strict and possesses an invariant global
attractor. We now establish the existence of an exponential attractor. To
establish the result, it suffices to verify Condition \ref{cond:Cestrella}. To
this end, let $\{\omega_{j}\}_{j\in\mathbb{N}}$ be a complete orthonormal
basis of $H$ satisfying
\[
-\Delta\omega_{j}=\lambda_{j}\omega_{j},\qquad(\omega_{j},\omega_{k}%
)=\delta_{jk},\qquad j,k=1,2,\ldots,
\]%
\[
0<\lambda_{1}\leq\lambda_{2}\leq\cdots\leq\lambda_{j}\leq\cdots,\qquad
\lambda_{j}\rightarrow\infty\text{ as }j\rightarrow\infty.
\]
Moreover, for a natural number $m$, define
\[
H_{1}^{m}:=\operatorname{span}\{\omega_{1},\omega_{2},\ldots,\omega
_{m}\},\qquad H_{2}^{m}:=(H_{1}^{m})^{\perp}.
\]
Now, let $u\in H$. It can be uniquely written as
\[
u=P_{m}u+(I-P_{m})u:=u_{1}+u_{2},\qquad u_{1}\in H_{1}^{m},\;u_{2}\in
H_{2}^{m},
\]
where $P_{m}:H\rightarrow H_{1}^{m}$ is the orthogonal projection. Multiplying
\eqref{Eq-reaccion-difusion1} by $u_{2}$ and taking the inner product in
$L^{2}(\Omega)$, we obtain
\begin{equation}
\int_{\Omega}u_{t}u_{2}\,dx+\int_{\Omega}\nabla u\nabla u_{2}\,dx+\int%
_{\Omega}f(u)u_{2}\,dx=\int_{\Omega}g\,u_{2}\,dx,
\label{eq2-teorema-atractor expoencial-reacc-dif}%
\end{equation}
and hence
\begin{equation}
\frac{1}{2}\frac{d}{dt}\Vert u_{2}\Vert_{2}^{2}+\Vert u_{2}\Vert_{V}^{2}%
=\int_{\Omega}g\,u_{2}\,dx-\int_{\Omega}f(u)u_{2}\ dx.
\label{eq3-teorema-atractor expoencial-reacc-dif}%
\end{equation}
Then, the first term on the right-hand side of
\eqref{eq2-teorema-atractor expoencial-reacc-dif} can be estimated as
\begin{align}
(g,u_{2})  &  =\big((I-P_{m})g,u_{2}\big)\leq\Vert(I-P_{m})g\Vert_{2}\,\Vert
u_{2}\Vert_{2}\label{estimacion-para-g}\\
&  \leq\left\Vert g\right\Vert _{2}^{2}+\frac{1}{4}\left\Vert u_{2}\right\Vert
_{2}^{2}.\nonumber
\end{align}
Using the growth condition \eqref{condicion-crecimiento}, we obtain
\[
\int_{\Omega}|f(u)|\,|u_{2}|\,dx\leq C_{1}\int_{\Omega}\bigl(1+|u|^{p-1}%
\bigr)|u_{2}|\,dx.
\]
For the first term, we apply H\"{o}lder's and Young's inequalities, which
yields
\[
C_{1}\int_{\Omega}|u_{2}|\,dx\leq C_{1}|\Omega|^{\frac{1}{2}}\Vert u_{2}%
\Vert_{2}\leq\frac{1}{4}\Vert u_{2}\Vert_{2}^{2}+C_{1}^{2}|\Omega|.
\]
For the second term, we again use H\"{o}lder's inequality, now with conjugate
exponents $\frac{p}{p-1}$ and $p$. Thus,
\[
C_{1}\int_{\Omega}|u|^{p-1}|u_{2}|\,dx\leq C_{1}\left(  \int_{\Omega}%
|u|^{p}\,dx\right)  ^{\frac{p-1}{p}}\left(  \int_{\Omega}|u_{2}|^{p}%
\,dx\right)  ^{\frac{1}{p}}=C_{1}\Vert u\Vert_{p}^{\,p-1}\Vert u_{2}\Vert
_{p}.
\]
Combining the previous estimates, we conclude that
\begin{equation}
\bigl|(f(u),u_{2})\bigr|\leq C_{1}^{2}|\Omega|+\frac{1}{4}\Vert u_{2}\Vert
_{2}^{2}+C_{1}\Vert u\Vert_{p}^{\,p-1}\Vert u_{2}\Vert_{p},
\label{acotamiento-f-producto-u2}%
\end{equation}
Then, from \eqref{eq3-teorema-atractor expoencial-reacc-dif},
\eqref{estimacion-para-g} and \eqref{acotamiento-f-producto-u2}, we obtain
\begin{equation}
\frac{1}{2}\frac{d}{dt}\Vert u_{2}\Vert_{2}^{2}+\Vert u_{2}\Vert_{V}^{2}\leq
C_{1}^{2}\left\vert \Omega\right\vert +\frac{1}{2}\left\Vert u_{2}\right\Vert
_{2}^{2}+C_{1}\left\Vert u\right\Vert _{p}^{p-1}\left\Vert u_{2}\right\Vert
_{p}. \label{eq4-estimaciU}%
\end{equation}
We now need a uniform bound for the norm $\Vert u\Vert_{p}^{p-1}$ for large
times. It follows from (\ref{eq5-estima-para-f-reac-dif-absor-regular}) (see
also \cite[pp.~625]{KV06}) that
\[
\Vert u(t)\Vert_{2}\leq\Vert u(0)\Vert_{2}e^{-\alpha t}+Q,
\]
for some constants $\alpha,Q>0$. Consequently, $\sup_{t\geq0}\Vert
u(t)\Vert_{2}<R(B)$, where $u(0)\in B$ and $B$ is a bounded set. By Theorem
\ref{Teorema-acotamiento-en L-infinito}, there exist $T>0$ and $M>0$, where
$M$ depends on $B$, such that for every weak solution $u$,
\[
\Vert u(t)\Vert_{\infty}\leq M,\ \text{ \ for all \ }t\geq T.
\]
Since $\Omega$ is bounded, we have
\[
\Vert u(t)\Vert_{p}\leq|\Omega|^{\frac{1}{p}}\Vert u\Vert_{\infty},
\]
and therefore
\begin{equation}
\Vert u(t)\Vert_{p}^{p-1}\leq|\Omega|^{\frac{p-1}{p}}M^{p-1},\qquad\forall
t\geq T. \label{eq:acotamientouniforme1}%
\end{equation}
By Lemma \ref{BoundedLp}, there exists a constant $K>0$ such that
\[
\Vert u_{2}(t)\Vert_{p}\leq K\Vert u(t)\Vert_{p}\leq KM\left\vert
\Omega\right\vert ^{\frac{1}{p}}.
\]
Hence,
\begin{equation}
C_{1}\Vert u(t)\Vert_{p}^{p-1}\Vert u_{2}(t)\Vert_{p}\leq C_{1}K\left\vert
\Omega\right\vert M^{p}. \label{eq:acotamientouniforme1a}%
\end{equation}
Now, using the spectral property of the Laplacian, we have
\begin{equation}
\Vert u_{2}\Vert_{V}^{2}\geq\lambda_{m+1}\Vert u_{2}\Vert_{2}^{2}.
\label{Prop-espect-laplaciano}%
\end{equation}
Therefore, combining \eqref{eq4-estimaciU}, \eqref{eq:acotamientouniforme1a},
and \eqref{Prop-espect-laplaciano}, we obtain
\[
\frac{d}{dt}\,\Vert u_{2}\Vert_{2}^{2}+\Big(2\lambda_{m+1}-1\Big)\Vert
u_{2}\Vert_{2}^{2}\leq C,
\]
where $C>0$. Finally, applying Gronwall's inequality gives
\begin{equation}
\Vert u_{2}(t)\Vert_{2}^{2}\leq\Vert u_{2}(T)\Vert_{2}^{2}\,e^{-(2\lambda
_{m+1}-1)(t-T)}+\frac{C}{2\lambda_{m+1}-1},\qquad t\geq T.
\label{eq:Eq-Reac-Dif-satisface-condicionC}%
\end{equation}
Hence, Condition~(\ref{cond:Cestrella}) is satisfied. Therefore, by Theorem
\ref{condicionC*-implica-Expo-K-Dici}, the multivalued semiflow $G$ generated
by the weak solutions of problem \eqref{Eq-reaccion-difusion1} is globally
exponentially $\kappa$-dissipative. Finally, using Lemmas
\ref{flujoINTERMEDIOestrictograficacerrada},
\ref{flujoINTERMEDIOestrictocompacto} and Theorem
\ref{existenciaatractorexponencial}, we conclude that the multivalued semiflow
$G$ possesses an exponential attractor.
\end{proof}


\subsection{Existence of a Weak Exponential Attractor for the Semiflow of
Regular Solutions}


In this subsection, we consider the multivalued semiflow $G_{r}$ generated
by the regular solutions of problem \eqref{Eq-reaccion-difusion1}. Using the
dissipative estimates established above, we derive a uniform bound in $%
L^{p}(\Omega)$ for large times. This estimate allows us to verify Condition %
\ref{cond:Cestrella} and, consequently, to apply the abstract results to
obtain a weak exponential attractor for $G_{r}$. Since the semiflow $G_{r}$
could be non-strict, we make use of the new theorem \ref%
{existenciaatractorexponencialdebil}.


\begin{theorem}
\label{existencia-atractor-expoencial-debil}

Let $G_{r}$ be the multivalued semiflow generated by the regular solutions
of problem \eqref{Eq-reaccion-difusion1}. We assume that conditions %
\eqref{condicion-para termino no homogeneo} -- \eqref{condicon-disipacidad}
and \eqref{exponente-critico} are satisfied. Then $G_{r}$ possesses a weak
exponential attractor.
\end{theorem}


\begin{proof}
Reasoning similarly to Theorem
\ref{Teorema-existencia-atractor-expoencial-Ec-Reac-Difu}, there exists
$K_{1},K_{2}>0$ such that
\begin{equation}
\frac{1}{2}\frac{d}{dt}\Vert u_{2}\Vert_{2}^{2}+\Vert u_{2}\Vert_{V}^{2}\leq
K_{1}+\frac{1}{2}\Vert u_{2}\Vert_{2}^{2}+K_{2}\Vert u\Vert_{p}^{\,p-1}\Vert
u_{2}\Vert_{p}. \label{eq-estimaciU-regular}%
\end{equation}
Now we need a uniform bound for the norm $\Vert u\Vert_{p}$ for large times
$t$. Reasoning similarly to Theorem
\ref{existencia-conjunto absorvente-ec-reac-dif}, there exist $T_{0}>0$,
$\rho_{0}>0$ and $K_{3}>0$ such that
\begin{equation}
\Vert u(t)\Vert_{2}^{2}\leq\rho_{0},\quad\text{for all }t\geq T_{0},
\label{eq-acotamiento-normaenL2-sol-regular}%
\end{equation}
and
\begin{equation}
\int_{t}^{t+1}\left(  \Vert u(s)\Vert_{V}^{2}+2\int_{\Omega}F(u(s))\right)
\,ds\leq K_{3},\quad\forall t\geq T_{0}.
\label{eq-segunda-ecua-integral-para -lema-unif-gro-regular}%
\end{equation}
Then, following again the same reasoning used in Theorem
\ref{existencia-conjunto absorvente-ec-reac-dif}, the equation
\eqref{Eq-reaccion-difusion1} is multiplied by $u_{t}$, and using
\cite[p.102]{SY2002} we obtain
\[
\Vert u_{t}\Vert_{2}^{2}+\frac{1}{2}\frac{d}{dt}\Vert u\Vert_{V}^{2}+\frac
{d}{dt}\int_{\Omega}F(u)\,dx=\int_{\Omega}gu_{t}\,dx.
\]
By Young's inequality,
\[
\int_{\Omega}gu_{t}\,dx\leq\frac{1}{2}\Vert u_{t}\Vert_{2}^{2}+\frac{1}%
{2}\Vert g\Vert_{2}^{2}.
\]
Thus,
\[
\frac{1}{2}\Vert u_{t}\Vert_{2}^{2}+\frac{1}{2}\frac{d}{dt}\Vert u\Vert
_{V}^{2}+\frac{d}{dt}\int_{\Omega}F(u)\,dx\leq\frac{1}{2}\Vert g\Vert_{2}%
^{2},
\]
and then
\begin{equation}
\frac{d}{dt}\left(  \Vert u\Vert_{V}^{2}+2\int_{\Omega}F(u)\,dx\right)
\leq\Vert g\Vert_{2}^{2}. \label{eq-ecu-derivada-para-lema-unif-gron-regular}%
\end{equation}
Now, using \eqref{eq-segunda-ecua-integral-para -lema-unif-gro-regular},
\eqref{eq-ecu-derivada-para-lema-unif-gron-regular}, and applying the uniform
Gronwall lemma, there exist $T=T_{0}+1$ and $M_{1}>0$ such that
\begin{equation}
\Vert u(t)\Vert_{V}^{2}+2F(u(t))\leq M_{1},\qquad\forall t\geq T,
\label{eq-acotamiento-norma-H01-regular}%
\end{equation}
and it follows from \eqref{eq-acotamiento-norma-H01-regular} and
\eqref{consecuancia-par-F}, using the embedding $H_{0}^{1}(\Omega)\subset
L^{2^{\ast}}(\Omega)$, where $2^{\ast}=\dfrac{2d}{d-2}$, that there exists
$K_{4}>0$ such that
\begin{equation}
\Vert u(t)\Vert_{2^{\ast}}^{2}\leq K_{4}\Vert u(t)\Vert_{V}^{2}\leq
K_{4}\big(M_{1}+D_{2}\big),\qquad\forall t\geq T.
\label{eq-acotamiento-norma-SGN}%
\end{equation}
It then follows from \eqref{eq-acotamiento-norma-SGN} and (\ref{H1enLp}) that
there exists $M_{2}>0$ such that
\begin{equation}
\Vert u(t)\Vert_{p}^{p-1}\leq M_{2},\quad\forall t\geq T.
\label{eq-acotamieno-en-LP-regular}%
\end{equation}
Applying Young's inequality and (\ref{H1enLp}), there exists $K_{5}>0$ such
that
\begin{equation}
K_{2}\Vert u\Vert_{p}^{p-1}\Vert u_{2}\Vert_{p}\leq\frac{1}{2}\Vert u_{2}%
\Vert_{V}^{2}+\frac{1}{2}K_{2}^{2}K_{5}^{2}M_{2}^{2}.
\label{eq:acotamientouniforme2}%
\end{equation}
Then, from \eqref{eq-estimaciU-regular} and \eqref{eq:acotamientouniforme2},
we obtain
\[
\frac{d}{dt}\,\Vert u_{2}\Vert_{2}^{2}+\Big(\lambda_{m+1}-1\Big)\Vert
u_{2}\Vert_{2}^{2}\leq\widehat{C},
\]
where $\widehat{C}>0$. Finally, applying Gronwall's inequality yields
\begin{equation}
\Vert u_{2}(t)\Vert_{2}^{2}\leq\Vert u_{2}(T)\Vert_{2}^{2}\,e^{-(\lambda
_{m+1}-1)(t-T)}+\frac{\widehat{C}}{\lambda_{m+1}-1},\qquad\forall t\geq T.
\label{eq:Eq-Reac-Dif-satisface-condicionC2}%
\end{equation}
Hence, Condition \ref{cond:Cestrella} is satisfied. Therefore, by Theorem
\ref{condicionC*-implica-Expo-K-Dici}, the multivalued semiflow $G_{r}$
generated by the regular solutions of problem \eqref{Eq-reaccion-difusion1} is
globally exponentially $\kappa$-dissipative. In addition,
(\ref{eq-acotamiento-normaenL2-sol-regular}) implies the existence of a
bounded absorbing set and from the inequality
(\ref{eq4-estima-para-f-reac-dif-absor-regular}) we infer that $\cup_{t\geq
0}G_{r}(t,B)$ is bounded for any bounded set $B$. Using Theorem
\ref{existenciaatractorexponencialdebil}, the semiflow $G_{r}$ possesses a
weak exponential attractor.
\end{proof}


\subsection{Existence of an Exponential Attractor for the Semiflow of Strong
Solutions}


The objective of this subsection is to establish the existence of an
exponential attractor for the multivalued semiflow $G_{s}$ generated by the
strong solutions of the reaction-diffusion problem %
\eqref{Eq-reaccion-difusion1}. To this end, we verify Condition~(\ref%
{cond:Cestrella}) by means of a spectral decomposition of the solutions and
an estimate for the high-frequency component. The additional regularity of
the strong solutions allows us to obtain the necessary estimates in $%
H_{0}^{1}(\Omega)$ and apply the abstract results developed above.



\begin{theorem}
Let $G_{s}$ be the multivalued semiflow generated by the strong solutions of
problem \eqref{Eq-reaccion-difusion1}. Assume that conditions %
\eqref{condicion-para termino no homogeneo}--\eqref{condicon-disipacidad}
and \eqref{exponente-critico} are satisfied. Then the semiflow $G_{s}$
possesses an exponential attractor.
\end{theorem}


\begin{proof}
We will show that $G_{s}$ is globally exponentially $\kappa$-dissipative. To
verify Condition \ref{cond:Cestrella}, let $B\subset H_{0}^{1}(\Omega)$ be a
bounded set. Then there exists a constant $R>0$ such that
\begin{equation}
\Vert u_{0}\Vert_{V}\leq R,\qquad\forall\,u_{0}\in B.\label{eq-radio-B}%
\end{equation}
Let $\{\omega_{j}\}_{j\geq1}$ be an orthonormal basis of $H$ consisting of
eigenfunctions of the operator $-\Delta$ with homogeneous Dirichlet boundary
conditions,
\[
-\Delta\omega_{j}=\lambda_{j}\omega_{j},\qquad0<\lambda_{1}\leq\lambda_{2}%
\leq\cdots,\qquad\lambda_{j}\rightarrow\infty.
\]
For each $m\in\mathbb{N}$, define the subspaces
\[
H_{1}^{m}=\operatorname{span}\{\omega_{1},\ldots,\omega_{m}\},\qquad H_{2}%
^{m}=(H_{1}^{m})^{\perp},
\]
and decompose the strong solution $u(t)$ as
\[
u(t)=P_{m}u(t)+(I-P_{m})u(t)=:u_{1}(t)+u_{2}(t),
\]
where $P_{m}:H\rightarrow H_{1}^{m}$ denotes the orthogonal projection onto
$H_{1}^{m}$. Multiplying equation \eqref{Eq-reaccion-difusion1} by $-\Delta
u_{2}$ and integrating over $\Omega$, we obtain
\begin{equation}
(u_{t},-\Delta u_{2})-(\Delta u,-\Delta u_{2})+(f(u),-\Delta u_{2})=(g,-\Delta
u_{2}).\label{eq-energia-u2}%
\end{equation}
Since $u_{t}=u_{1t}+u_{2t}$, where $u_{1t}\in H_{1}^{m}$ and $-\Delta u_{2}\in
H_{2}^{m}$, the orthogonality of $H_{1}^{m}$ and $H_{2}^{m}$ yields
\[
(u_{1t},-\Delta u_{2})=0.
\]
Therefore,
\[
(u_{t},-\Delta u_{2})=(u_{1t}+u_{2t},-\Delta u_{2})=(u_{2t},-\Delta u_{2}).
\]
By \cite[p.102]{SY2002} we obtain
\[
\frac{d}{dt}\Vert u_{2}\Vert_{V}^{2}=2(u_{2t},-\Delta u_{2}).
\]
On the other hand, using the decomposition $u=u_{1}+u_{2}$, we have
\[
(-\Delta u,-\Delta u_{2})=(-\Delta u_{1},-\Delta u_{2})+\Vert\Delta u_{2}%
\Vert_{2}^{2}.
\]
Since $-\Delta u_{1}\in H_{1}^{m}$ and $-\Delta u_{2}\in H_{2}^{m}$, by
orthogonality, $(-\Delta u_{1},-\Delta u_{2})=0$. Hence,
\[
(-\Delta u,-\Delta u_{2})=\Vert\Delta u_{2}\Vert_{2}^{2}.
\]
Consequently, identity \eqref{eq-energia-u2} reduces to
\begin{equation}
\frac{1}{2}\frac{d}{dt}\Vert u_{2}\Vert_{V}^{2}+\Vert\Delta u_{2}\Vert_{2}%
^{2}=(g,-\Delta u_{2})-(f(u),-\Delta u_{2}).\label{eq-energia-u2-2}%
\end{equation}
Applying Young's inequality to the term involving $g$, there exists $K_{1}>0$
such that
\[
|(g,-\Delta u_{2})|\leq\frac{1}{4}\Vert\Delta u_{2}\Vert_{2}^{2}+K_{1}\Vert
g\Vert_{2}^{2}.
\]
Now, by the growth condition \eqref{condicion-crecimiento},
\[
|(f(u),-\Delta u_{2})|\leq\int_{\Omega}|f(u)|\,|\Delta u_{2}|\,dx\leq
C_{1}\int_{\Omega}|\Delta u_{2}|\,dx+C_{1}\int_{\Omega}|u|^{p-1}|\Delta
u_{2}|\,dx.
\]
Applying H\"{o}lder's inequality to the first term and then Young's
inequality, there exists a constant $K_{2}>0$ such that
\begin{equation}
|(f(u),-\Delta u_{2})|\leq\frac{1}{8}\Vert\Delta u_{2}\Vert_{2}^{2}%
+K_{2}+C_{1}\Vert u\Vert_{2(p-1)}^{\,p-1}\Vert\Delta u_{2}\Vert_{2}%
.\label{eq-est-previa2}%
\end{equation}
By Lemma~\ref{regularidad_solucion-debil}, there exists $M(B)>0$ such that
\[
\Vert u(t)\Vert_{V}^{2}\leq M,\qquad\forall\,t\geq0.
\]
To control the nonlinear term in \eqref{eq-est-previa2}, observe that by
hypothesis \eqref{exponente-critico}, $p\leq\frac{2d-2}{d-2}$, and hence
$2p-2\leq\frac{2d}{d-2}$. Therefore, the continuous Sobolev embedding
$H_{0}^{1}(\Omega)\hookrightarrow L^{2p-2}(\Omega)$ implies the existence of a
constant $K_{3}>0$ such that
\[
C_{1}\Vert u\Vert_{2(p-1)}^{\,p-1}\Vert\Delta u_{2}\Vert_{2}\leq K_{3}\Vert
u\Vert_{V}^{\,p-1}\Vert\Delta u_{2}\Vert_{2}.
\]
Finally, applying Young's inequality once again, there exists $K_{4}>0$ such
that
\[
K_{3}\Vert u\Vert_{V}^{\,p-1}\Vert\Delta u_{2}\Vert_{2}\leq\frac{1}{8}%
\Vert\Delta u_{2}\Vert_{2}^{2}+K_{4}\Vert u\Vert_{V}^{\,2(p-1)}\leq\frac{1}%
{8}\Vert\Delta u_{2}\Vert_{2}^{2}+K_{4}M^{p-1}.
\]
Substituting these estimates into \eqref{eq-energia-u2-2}, we deduce
\begin{equation}
\frac{d}{dt}\Vert u_{2}\Vert_{V}^{2}+\Vert\Delta u_{2}\Vert_{2}^{2}\leq
C,\qquad\forall\,t\geq0,\label{eq-ddo-final}%
\end{equation}
where $C$ is a positive constant. Using the spectral characterization of the
operator $-\Delta$ on the subspace $H_{2}^{m}$, we obtain the inequality
$\Vert\Delta u_{2}\Vert_{2}^{2}\geq\lambda_{m+1}\Vert u_{2}\Vert_{V}^{2}$.
Substituting this into \eqref{eq-ddo-final}, we obtain
\begin{equation}
\frac{d}{dt}\Vert u_{2}(t)\Vert_{V}^{2}+\lambda_{m+1}\Vert u_{2}(t)\Vert
_{V}^{2}\leq C,\qquad\forall\,t\geq0.\label{eq-gronwall}%
\end{equation}
Applying Gronwall's lemma, we have
\[
\Vert u_{2}(t)\Vert_{V}^{2}\leq\Vert u_{2}(0)\Vert_{V}^{2}e^{-\lambda_{m+1}%
t}+\frac{C}{\lambda_{m+1}},\qquad\forall\,t\geq0.
\]
Hence, Condition \ref{cond:Cestrella} is satisfied. Therefore, by Theorem
\ref{condicionC*-implica-Expo-K-Dici}, the multivalued semiflow $G_{s}$
generated by the strong solutions of problem \eqref{Eq-reaccion-difusion1} is
globally exponentially $\kappa$-dissipative. Finally, using Lemma
\ref{flujoINTERMEDIOestrictograficacerrada},
\ref{flujoINTERMEDIOestrictocompacto} and Theorem
\ref{existenciaatractorexponencial}, we conclude that the multivalued semiflow
$G_{s}$ possesses an exponential attractor.
\end{proof}



\bigskip

\textbf{Funding }

The second author has been supported by Ministerio de Ciencia, Innovaci\'{o}%
n y Universidades, AEI and FEDER, grant PID2024-156228NB-I00, and by
Generalitat Valenciana, Conselleria de Educaci\'{o}n, Cultura, Universidades
y Empleo, grant CIAICO/2024/251\textbf{.}


\bigskip

\begin{thebibliography}{99}
\bibitem{Aguilar} A. Aguilar-Reyes, \emph{Existence of exponential
attractors for local and nonlocal parabolic partial differential equations},
Ph.D. Dissertation, University of Seville, 2026.

\bibitem{AguilarMarin26} A. Aguilar-Reyes, P. Mar\'{\i}n-Rubio, Exponential
attractors for a reaction-diffusion problem with nonlocal viscosity, J.
Differential Equations, \textbf{484} (2026), 114781.

\bibitem{AguilarMarin27} A. Aguilar-Reyes, P. Mar\'{\i}n-Rubio, Exponential
attractors for non-autonomous nonlocal reaction-diffusion equations, J.
Math. Anal. Appl., \textbf{565} (2027), 130918.

\bibitem{Aouadi2024} M. Aouadi, Continuity properties of pullback and
pullback exponential attractors for non-autonomous plate with p-Laplacian,
Appl. Math. Optim., \textbf{89,} (2024), 1-35.

\bibitem{Azevedo2023} V.T. Azevedo, E.M. Bonotto, A.C. Cunha, M.J.D.
Nascimento, Existence and stability of pullback exponential attractors for a
nonautonomous semilinear evolution equation of second order, J. Differential
Equations, \textbf{365} (2023), 521--559.

\bibitem{BabNic1995} A. Babin, B. Nicolaenko, Exponential attractors of
reaction-diffusion systems in an unbounded domains, J. Dynamics Differential
Equations, \textbf{7} (1995), 567--590.

\bibitem{HB2010} H. Brezis, \emph{Functional Analysis, Sobolev Spaces and
Partial Differential Equations}, Universitext, Springer, New York, 2010.

\bibitem{CKV2025} R. Caballero, P. Kalita, J. Valero, On $L^{\infty}$%
-estimates and the structure of the global attractor for weak solutions of
reaction-diffusion equations, Commun. Pure Appl. Anal., \textbf{24} (2025),
365--388.

\bibitem{CarvalhoSonner2013} A.N. Carvalho, S. Sonner, Pullback exponential
attractors for evolution processes in Banach spaces: theoretical results,
Commun. Pure Appl. Anal., \textbf{12} (2013), 3047--3071.

\bibitem{CV2002} V. V. Chepyzhov and M. I.Vishik, \emph{Attractors for
Equations of Mathematical Physics}, American Mathematical Society,
Providence, Rhode Island, 2002.

\bibitem{Czaja2014} R. Czaja, Pullback exponential attractors with
admissible exponential growth in the past, Nonlinear Anal., \textbf{104}
(2014), 90--108.

\bibitem{CzajaEfendiev2011I} R. Czaja, M. Efendiev, Pullback exponential
attractors for nonautonomous equations Part I: Semilinear parabolic
problems, J. Math. Anal. Appl., \textbf{381} (2011), 748--765.

\bibitem{CzajaEfendiev2011II} R. Czaja, M. Efendiev, Pullback exponential
attractors for nonautonomous equations Part II: Applications to
reaction--diffusion systems, J. Math. Anal. Appl., \textbf{381} (2011),
766--780.

\bibitem{DaGruKlee1963} L. Danzer, B. Gr\"{u}nbaum, V. Klee, Helly's theorem
and its relatives, in \textit{Convexity}, Proceedings of Symposia in Pure
Mathematics, American Mathematical Society, Providence, RI, \textbf{7}
(1963), 101--180.

\bibitem{KDeimling} K. Deimling, \emph{Nonlinear Functional Analysis},
Springer-Verlag, Berlin, 1985.

\bibitem{DN2001} L. Dung, B. Nicolaenko, Exponential attractors in Banach
spaces, Journal Dynamics Differential Equations, \textbf{13} (2001),
791--806.

\bibitem{EMN1992} A. Eden, A.J. Milani, B. Nicolaenko, Finite dimensional
exponential attractors for semilinear wave equations with damping, J. Math.
Anal. Appl., \textbf{169 }(1992), 408--419.

\bibitem{EFNT1994} A. Eden, C. Foias, B. Nicolaenko, R. Temam, \emph{\
Exponential Attractors for Dissipative Evolution Equations}, Wiley, Masson,
Paris, 1994.

\bibitem{EfendMiran1999} M. Efendiev, A. Miranville, Finite dimensional
attractors for reaction-diffusion equations in $\mathbb{R}^{n}$ with a
strong nonlinearity, Discrete Contin. Dyn. Syst., \textbf{5} (1999),
399--424.

\bibitem{EfendMiranvilleZelik2000} M. Efendiev, A. Miranville, S. Zelik,
Exponential attractors for a nonlinear reaction-diffusion system in $\mathbb{%
R}^{3}$, C. R. Acad. Sci. Paris, S\'{e}rie I, \textbf{330} (2000), 713--718.

\bibitem{EfendMiraZel2003} M. Efendiev, A. Miranville, S. Zelik, Infinite
dimensional exponential attractors for a non-autonomous reaction-diffusion
systems, Math. Nachr., \textbf{248-249} (2003), 72--96.

\bibitem{EMZ04} M. Efendiev, A. Miranville, S. Zelik, Infinite-dimensional
exponential attractors for nonlinear reaction--diffusion systems in
unbounded domains and their approximation, Proc. R. Soc. Lond. A, \textbf{460%
} (2004), 1107--1129.

\bibitem{EfendMiraZel2005} M. Efendiev, A. Miranville, S. Zelik, Exponential
attractors and finite-dimensional reduction for non-autonomous dynamical
systems, Proc. R. Soc. Edinb. A: Math., \textbf{135} (2005), 703-730.

\bibitem{EfendievYamamotoYagi2011} M. Efendiev, Y. Yamamoto, A. Yagi,
Exponential attractors for non-autonomous dissipative system, J. Math. Soc.
Japan, \textbf{63} (2011), 647--673.

\bibitem{FabGalusi1996} P. Fabrie, C. Galusinski, Exponential attractors for
a partially dissipative reaction system, Asymptotic Analysis, \textbf{12}
(1996), 329--354.

\bibitem{FGMZ04} P.Fabrie, C.Galusinski, A.Miranville, S.Zelik, Uniform
exponential attractors for a singularly perturbed damped wave equation,
Discrete Continuous Dynamical Systems, \textbf{10} (2004), 211--238.

\bibitem{Fabrie1998} P. Fabrie, A. Miranville, Exponential attractors for
nonautonomous first-order evolution equations, Discrete Contin. Dyn. Syst., 
\textbf{4} (1998), 225--240.

\bibitem{GalusiHnidMiranville} C. Galusinski, M. Hnid, A. Miranville,
Exponential attractors for nonautonomous partially dissipative equations,
Differential Integral Equations, \textbf{12} (1999), 1--22.

\bibitem{HuCaraballo2024} W. Hu, T. Caraballo, Exponential attractors for a
nonlocal delayed reaction-diffusion equation on an unbounded domain, Proc.
Am. Math. Soc., \textbf{152} (2024), 4785--4797.

\bibitem{HuCaraballo2024B} W. Hu, T. Caraballo, Pullback exponential
attractors with explicit fractal dimensions for non-autonomous partial
functional differential equations, Journal of Nonlinear Science, \textbf{34}
(2024), 27.

\bibitem{KapVal2009} A.~V. Kapustyan and J.~Valero, On the Kneser property
for the complex Ginzburg--Landau equation and the Lotka--Volterra system
with diffusion, J. Math. Anal. Appl., \textbf{357} (2009), 254--272.

\bibitem{KPV} A. V. Kapustyan, A. V. Pankov and J. Valero, \emph{On global
attractors of multivalued semiflows generated by the 3D B\'{e}nard system},
Set-Valued Var. Anal., 20 (2012), 445-465.

\bibitem{KKV14} O.V. Kapustyan, O.P. Kasyanov, J.Valero, \emph{Structure and
regularity of the global attractor of a reaction-diffusion equation with
non-smooth nonlinear term}, Discrete and Continuous Dynamical Systems, 
\textbf{34} (2014), 4155--4182.

\bibitem{KV06} A.V. Kapustyan, J. Valero, On the connectedness and
asymptotic behaviour of solutions of reaction-diffusion systems, J. Math.
Anal. Appl., \textbf{323} (2006), 614--633.

\bibitem{KMV08} O.V. Kapustyan, V.S. Melnik, J. Valero, V.V. Yasinsky, \emph{%
Global Attractors of Multivalued Dynamical Systems and Evolution Equations
Without Uniqueness}, Naukova Dumka, Kyiv, 2008.

\bibitem{KV13} P. Kloeden, P. Mar\'{\i}n-Rubio, J. Valero, The envelope
attractor of non-strict multivalued dynamical systems with application to
the 3D--Navier--Stokes and reaction--diffusion equations, Set-Valued Var.
Anal., \textbf{21} (2013), 517--540.

\bibitem{LangaMiranvilleReal2010} J.A. Langa, A. Miranville, J. Real,
Pullback exponential attractors, Discrete Contin. Dyn. Syst., \textbf{26}
(2010), 1329--1357.

\bibitem{LiWangZhao2015} Y. Li, S. Wang, T. Zhao, The existence of pullback
exponential attractors for nonautonomous dynamical system and applications
to nonautonomous reaction diffusion equations, J. Appl. Anal. Comput., 
\textbf{5} (2015), 388--405.

\bibitem{LiZhangWei2015} Y. Li, Y. Zhang, X. Wei, Pullback exponential
attractors for nonautonomous reaction diffusion equations in $H_{0}^{1}$,
Journal of Applied Mathematics and Physics, \textbf{3} (2015), 730--736.

\bibitem{LiuMa09} S. Liu, Q Ma, Exponential attractors for a nonclassical
diffusion equation, Electronic Journal of Differential Equations, \textbf{9}
(2009), 87--90.

\bibitem{MWZ} Q. F. Ma, S. H. Wang and C. K. Zhong, Necessary and sufficient
conditions for the existence of global attractors for semigroups and
applications, Indiana Univ. Math. J., \textbf{51} (2002), 1541--1570.

\bibitem{MeVa98} V.S. Melnik, J. Valero, On attractors of multivalued
semiflows and differential inclusions, Set-Valued Anal., \textbf{6} (1998),
83--111.

\bibitem{Miranville98} A. Miranville, Exponential attractors for
nonautonomous evolution equations, Appl. Math. Lett., \textbf{11} (1998),
19--22.

\bibitem{Prazak} D. Prazak, A necessary and sufficient condition for the
existence of an exponential attractor, Cent. Eur. J. Math., \textbf{1}
(2003), 411--417.

\bibitem{Robinson2001} J. C. Robinson, \emph{Infinite-Dimensional Dynamical
Systems: An Introduction to Dissipative Parabolic PDEs and the Theory of
Global Attractors}, Cambridge University Press, Cambridge, 2001.

\bibitem{SY2002} G. R. Sell and Y. You, \emph{Dynamics of Evolutionary
Equations}, Springer, 2002.

\bibitem{SunYangZhong2006} C.~Y. Sun, M.~H. Yang and C.~K. Zhong, Global
attractors for the wave equation with nonlinear damping, J. Differential
Equations, \textbf{227} (2006), 427--443.

\bibitem{Temam} R. Temam, \emph{Navier-Stokes equations}, North-Holland,
Amsterdam, 1979.

\bibitem{Temam1997} R. Temam, \emph{Infinite-Dimensional Dynamical Systems
in Mechanics and Physics}, 2nd ed., Applied Mathematical Sciences, Vol. 68,
Springer-Verlag, New York, 1997.

\bibitem{WangYang2019} Y. Wang, L. Yang, Global exponential attraction for
multi-valued semidynamical systems with application to delay differential
equations without uniqueness, Discrete Contin. Dyn. Syst., Ser. B, \textbf{24%
} (2019), 1961--1987.

\bibitem{YangLi2018} Z. Yang, Y. Li, Criteria on the existence and stability
of pullback exponential attractors and their application to non-autonomous
Kirchhoff wave models, Discrete Contin. Dyn. Syst., \textbf{38} (2018),
2629--2653.

\bibitem{ZKYZ2017} J. Zhang, P.E. Kloeden, M. Yang, C. Zhong, Global
exponential k-dissipative semigroups and exponential attraction, Discrete
Contin. Dyn. Syst., \textbf{37} (2017), 3487--3502.

\bibitem{ZhongSunNiu2005} C.~K. Zhong, C.~Y. Sun and M.~F. Niu, On the
existence of global attractor for a class of infinite dimensional
dissipative nonlinear dynamical systems, Chin. Ann. Math., Ser. B, \textbf{26%
} (2005), 393--400.

\bibitem{ZhongZhong12} Y. Zhong, Ch. Zhong, Exponential attractors for
semigroups in Banach spaces, Nonlinear Anal., \textbf{75} (2012), 1799--1809.
\end{thebibliography}
\end{document}